\documentclass[11pt]{amsart}
\usepackage[margin=1in]{geometry}
\usepackage{amsmath,amssymb,amsthm,mathtools}
\usepackage[mathscr]{euscript}
\usepackage{enumitem}
\usepackage{mathrsfs}
\usepackage[colorlinks=true,linkcolor=blue,citecolor=blue,urlcolor=blue]{hyperref}
\numberwithin{equation}{section}

\newtheorem{theorem}{Theorem}[section]
\newtheorem{proposition}[theorem]{Proposition}
\newtheorem{lemma}[theorem]{Lemma}
\newtheorem{corollary}[theorem]{Corollary}
\newtheorem{assumption}[theorem]{Assumption}
\newtheorem{definition}[theorem]{Definition}
\newtheorem{remark}[theorem]{Remark}

\DeclareMathOperator{\diag}{diag}

\DeclareMathOperator{\Cov}{Cov}

\DeclareMathOperator{\supp}{supp}

\newcommand{\E}{\mathbb E}
\newcommand{\Pbb}{\mathbb P}

\newcommand{\R}{\mathbb R}

\newcommand{\one}{\mathbf 1}

\title[Finite-Population Markov Chains]{Finite-Population Markov Chains Generated by Quadratic Stochastic Heredity Operators}

\author[L. Accardi]{Luigi Accardi}
\address{Department of Economics and Finance\\ University of Rome Tor Vergata\\ Via Columbia 2, 00133 Rome, Italy}
\email{accardi@volterra.uniroma2.it}

\author[F. Mukhamedov]{Farrukh Mukhamedov$^*$}
\address{Department of Mathematical Sciences, College of Science, United Arab Emirates University, P.O. Box 15551, Al Ain, Abu Dhabi, United Arab Emirates}
\email{far75m@yandex.ru; farrukh.m@uaeu.ac.ae}

\thanks{$^*$Corresponding author}

\begin{document}

\begin{abstract}
Quadratic stochastic operators (QSOs) describe the deterministic evolution of
type frequencies when offspring or transmitted types are produced by pairs of
parental or interacting types. We associate with every such heredity tensor a finite-population Markov chain: if the present population has empirical composition $x$, the next generation is sampled from the multinomial distribution with parameter $V(x)$.  This construction gives a Wright--Fisher-type stochastic companion of an arbitrary quadratic stochastic operator and makes finite-size genetic drift, fixation, loss of types, and stationary variability accessible within the QSO framework.  We characterize the transition structure in terms of the zero pattern of the heredity tensor, including closed faces, support reachability, communication classes, absorbing monomorphic states, and the special Volterra case.  We compute exact conditional moments and prove finite-time concentration, a law of large numbers, and Gaussian fluctuation limits.  Under strict positivity, uniform global attraction, and linear stability of a fixed point, the invariant laws concentrate near the deterministic equilibrium and the stationary fluctuations converge to the Gaussian law determined by a discrete Lyapunov equation.  The results provide a quantitative finite-population extension of deterministic QSO dynamics with direct interpretations in population genetics, phenotype inheritance, and evolutionary interaction models.
\end{abstract}



\maketitle

\section{Introduction}
\label{sec:introduction}

Many models of heredity and evolutionary interaction are formulated as
deterministic recursions for population frequencies.  This description is
appropriate in an infinite-population limit, but an observed population is
finite: reproduction introduces sampling variation, rare types may disappear,
monomorphic states may be reached, and a stable polymorphic composition is
surrounded by persistent fluctuations.  A basic question is therefore how a
deterministic heredity law should be converted into a finite-population process
without changing the biological mechanism encoded by that law.  In this paper
we answer this question for quadratic stochastic operators (QSOs).  The
resulting construction connects the algebraic and dynamical theory of QSOs with
finite-population phenomena such as genetic drift, loss and recovery of types,
fixation, and stochastic variation around an equilibrium.

Let
\[
  \Delta_d=\left\{x=(x_1,\ldots,x_d)\in[0,1]^d:
  \sum_{j=1}^d x_j=1\right\}
\]
be the simplex of type-frequency vectors.  A QSO is a map
$V:\Delta_d\to\Delta_d$ of the form
\begin{equation}\label{eq:qso-intro}
  V_j(x)=\sum_{h,k=1}^d c_{hk}^j x_hx_k,
  \qquad j=1,\ldots,d,
\end{equation}
where
\begin{equation}\label{eq:tensor-stochasticity-intro}
  c_{hk}^j\geq0,
  \qquad
  \sum_{j=1}^d c_{hk}^j=1,
  \qquad 1\leq h,k\leq d .
\end{equation}
The vector $c_{hk}=(c_{hk}^1,\ldots,c_{hk}^d)$ is a probability distribution on
the type set.  Biologically, a type may represent an allele, genotype,
phenotype, reproductive class, or interacting strategy, according to the
application.  The coefficient $c_{hk}^j$ is then the probability that an
ordered pair of parental, interacting, or sampled types $(h,k)$ produces or
transmits type $j$.  Consequently, the heredity tensor can describe Mendelian
or non-Mendelian transmission, mutation, recombination, hybridization,
phenotype switching, or pairwise evolutionary interaction.  If the two types
are sampled independently from a population with composition $x$, then the
pair $(h,k)$ occurs with probability $x_hx_k$, and \eqref{eq:qso-intro} is the
offspring-type distribution predicted by the heredity mechanism.

The deterministic iteration
\begin{equation}\label{eq:deterministic-orbit-intro}
  x_{n+1}=V(x_n)
\end{equation}
has a long history in mathematical population genetics, genetic algebra, and
nonlinear dynamics on the simplex.  It goes back to Bernstein's formulation of
Mendelian population laws and was subsequently developed in the algebraic and
dynamical literature on heredity and population genetics
\cite{Bernstein1924,WorzBusekros1980,Lyubich1992,HofbauerSigmund1998,RozP}.
Modern surveys emphasize that even deterministic QSOs exhibit a rich range of
behaviours and leave open problems concerning fixed points, regularity,
invariant faces, and limit sets \cite{GanikhodzhaevRozikov2009,QM26}.  Structured
classes of QSOs, including Volterra, bisexual, and many-loci models, continue to
be studied \cite{CastanosJamilovRozikov2018,Boxonov2023}.

For biological applications, however, \eqref{eq:deterministic-orbit-intro} is
only an infinite-population prediction for the mean composition.  It cannot by
itself assign a probability to the loss of a rare type, determine whether an
absent type can be regenerated, identify the recurrent population states at a
fixed population size, or quantify the covariance of fluctuations around a
stable polymorphic equilibrium.  These effects are central in classical
population genetics and finite-population evolutionary theory
\cite{Wright1931,CrowKimura1970,Ewens2004,Burger2000,B14,Nowak2006}.  They also
matter when a deterministic QSO is used to interpret biological data: two
heredity tensors can generate similar mean trajectories while allowing
different losses, recoveries, or long-run fluctuations in finite populations.

We therefore associate with every QSO a canonical finite-population Markov
chain.  For a fixed population size $M\geq1$, let
\[
  S_M=\{N\in\mathbb N_0^d: |N|_1=M\}
\]
be the set of population count vectors.  If the present population is $N$ and
$x=N/M$, the next generation is sampled according to
\begin{equation}\label{eq:main-kernel-intro}
  K_M(N,L)
  =
  \frac{M!}{L_1!\cdots L_d!}
  \prod_{j=1}^d V_j(N/M)^{L_j},
  \qquad L\in S_M .
\end{equation}
Equivalently,
\begin{equation}\label{eq:multinomial-transition-intro}
  X_{n+1}^M\mid X_n^M=N
  \sim
  \operatorname{Multinomial}\bigl(M,V(N/M)\bigr).
\end{equation}
This is a Wright--Fisher-type sampling model in which the state-dependent
offspring probabilities are generated by an arbitrary quadratic heredity
tensor.  Its empirical process $x_n^M=X_n^M/M$ satisfies
\begin{equation}\label{eq:mean-field-identity-intro}
  \mathbb E\left[x_{n+1}^M\mid\mathcal F_n^M\right]
  =V(x_n^M),
\end{equation}
so the deterministic QSO is exactly the conditional mean dynamics of the
finite population.  The conditional covariance is of order $M^{-1}$; hence the
model separates the heredity mechanism, represented by $V$, from the sampling
variation caused by finite population size.

This separation gives the model a direct biological interpretation.  The
positive coefficients of the tensor specify which offspring types can be
produced from the types currently present.  Their zero pattern therefore
determines whether a lost type can reappear, which collections of types are
closed under reproduction, and which monomorphic populations are absorbing.
The magnitudes of the coefficients determine the deterministic drift and the
local propagation of random fluctuations.  Thus the same tensor controls both
qualitative questions about the persistence of diversity and quantitative
questions about finite-population variability.  In particular, Volterra
heredity forbids the regeneration of an absent type, whereas strictly positive
heredity continually permits every type to be produced.  These mechanisms have
different finite-population consequences even when attention to deterministic
orbits alone does not reveal them.

\paragraph{Relation with related work.}
The construction is close in spirit to Wright--Fisher sampling, but its point
of departure is different.  Classical Wright--Fisher models usually begin
with specified mechanisms such as mutation, selection, recombination, or
allele segregation and then analyze fixation, diffusion approximations, or
equilibrium allele distributions
\cite{Wright1931,CrowKimura1970,Ewens2004,Burger2000,ChalubSouza2016}.  Here the
input is an arbitrary QSO tensor $C=(c_{hk}^j)$, and the question is which
finite-population chain is canonically generated by that tensor.  The QSO
structure is consequently the organizing principle: the zero pattern of $C$
determines possible type production and loss, its quadratic polynomial form
determines drift and linear response, and its deterministic fixed points
determine candidate stationary fluctuation regimes.

\paragraph{Comparison with quadratic stochastic processes.}
The present construction should also be distinguished from the theory of
quadratic stochastic processes (QSPs)
\cite{SarymsakovGanikhodzhaev1990,GanikhodzhaevRozikov2009,
MukhamedovSuparHee2013,MamurovRozikovXudayarov2020,QM26}.  In the standard
finite-state formulation, a QSP is described by a two-parameter family of
cubic stochastic matrices
\[
  P^{[s,t]}=\bigl(P_{hk,j}^{[s,t]}\bigr)_{h,k,j=1}^d,
  \qquad s<t,
\]
where $P_{hk,j}^{[s,t]}$ represents the probability that an interaction of
types $h$ and $k$ at time $s$ produces type $j$ at time $t$.  The family is
required to satisfy a nonlinear analogue of the Chapman--Kolmogorov equation,
with the intermediate population distribution entering the composition law.
QSPs therefore describe the evolution of pair-interaction transition laws over
arbitrary time intervals and may be time-inhomogeneous or continuous in time.

By contrast, in the present paper the heredity tensor $C$ is a fixed
one-generation rule, and the associated QSO $V$ gives the conditional mean
offspring composition.  The kernel $K_M$ in \eqref{eq:main-kernel-intro} is an
ordinary time-homogeneous Markov kernel on the finite population space $S_M$;
its iterates satisfy the usual Chapman--Kolmogorov identity
\[
  K_M^{n+m}(N,L)
  =\sum_{R\in S_M}K_M^n(N,R)K_M^m(R,L).
\]
Thus the quadratic dependence occurs inside the one-step multinomial parameter
$V(N/M)$, not in the composition law of the population transition kernels.
Moreover, a QSP evolves transition probabilities and population distributions
at the type level, whereas our chain explicitly represents a population of
exactly $M$ individuals and hence generates sample-path phenomena such as
finite-size drift, random loss, fixation, and stationary sampling variability.
The two approaches are complementary: a QSP can model a genuinely
time-dependent interaction mechanism, while the multinomial lifting developed
here quantifies the finite-population noise associated with a prescribed
one-step QSO.  In particular, whenever the unit-time slices of a QSP define
time-dependent heredity tensors, the same lifting suggests a
time-inhomogeneous finite-population extension; that extension lies beyond the
scope of the present work.

The approximation methods used below are related to the general theory of
density-dependent and large-population Markov chains.  Kurtz-type approximation
theorems, differential-equation approximations for Markov chains, and
mean-field stationary-regime results provide broad frameworks for laws of large
numbers, fluctuation limits, and convergence of invariant measures
\cite{Kurtz1970,Kurtz1981,EthierKurtz1986,DarlingNorris2008,BenaimLeBoudec2011}.
Our contribution is not a new general probability theorem.  It is a
QSO-specific finite-population theory in which the support geometry,
finite-state communication, exact moment formulas, fluctuation recursions, and
stationary Gaussian approximation are expressed directly in terms of the
heredity tensor.  This formulation makes the probabilistic conclusions usable
without first translating the QSO into a different modeling framework.

The biological gain is that the finite chain answers questions that the
deterministic map alone cannot settle.  At a fixed population size, which types
can disappear or be recovered?  Which hereditary classes form terminal
recurrent regimes?  When does sampling force eventual fixation, despite a
deterministic trajectory that remains polymorphic?  How does a locally stable
heredity law transmit newly generated sampling noise from one generation to the
next?  The results below answer these questions through the support map, the
communication graph, and the derivative of $V$.

The main contributions and their biological consequences are as follows.
\begin{enumerate}[label=(\roman*)]
\item We construct the finite-population Markov chain generated by an arbitrary
quadratic heredity tensor.  It provides a sampling model for a population of
fixed size whose conditional offspring composition is exactly the QSO
prediction.

\item We characterize the support structure in tensor terms.  For a set $A$ of
present types,
\[
  \Phi(A)=\{j:\exists h,k\in A\text{ with }c_{hk}^j>0\}
\]
is the set of types that can be produced from $A$.  This map determines closed
faces, one-step support changes, communication classes through a support graph,
absorbing monomorphic states, and the Volterra case.  Biologically, it gives a
complete finite-population classification of possible type loss, recovery, and
eventual confinement to a hereditary class.

\item We compute exact conditional moments and polynomial moment expansions.
In particular,
\[
  \operatorname{Cov}\left(x_{n+1}^M\mid\mathcal F_n^M\right)
  =
  \frac1M\left[\operatorname{diag}(V(x_n^M))
  -V(x_n^M)V(x_n^M)^{\mathsf T}\right],
\]
which identifies the magnitude and correlation structure of the genetic or
demographic sampling noise produced in one generation.

\item We prove finite-time concentration estimates, a law of large numbers,
and a central limit theorem.  If $v_{n+1}=V(v_n)$ and
$Z_n^M=\sqrt M(x_n^M-v_n)$, then on every fixed time interval the fluctuations
converge to
\[
  Z_{n+1}=DV(v_n)Z_n+\xi_{n+1},
\]
where the innovation covariance is the multinomial covariance at $V(v_n)$.
This recursion separates variation newly created by finite sampling from the
amplification or damping of inherited variation by the local heredity dynamics.

\item We analyze invariant laws near stable deterministic equilibria.  Under
strict positivity, uniform global attraction, and linear stability of a fixed
point $r$, the finite chain has a unique invariant law, its empirical
composition concentrates at $r$, and the stationary $M^{1/2}$-fluctuations
converge to a centered Gaussian law.  The limiting covariance solves the
discrete Lyapunov equation determined by $DV(r)$ and the multinomial covariance
at $r$.  It therefore gives an explicit large-population approximation to the
long-run variances and correlations of type frequencies around a stable
polymorphic state.
\end{enumerate}

Taken together, these results show precisely which deterministic QSO
predictions remain valid for large but finite populations and which biological
phenomena require a genuinely stochastic description.  The finite-time limit
recovers the deterministic QSO trajectory, while the communication analysis
and invariant-law results describe loss, fixation, recurrent diversity, and
equilibrium variability on longer time scales.  The distinction is essential:
letting $M\to\infty$ over a fixed number of generations and first examining the
long-run behaviour of a finite population need not lead to the same biological
conclusion.

The paper is organized as follows.  Section~\ref{sec:finite-population-chain}
constructs the finite-population chain and records its biological meaning.
Section~\ref{sec:structural-properties} studies supports, invariant faces,
communication classes, absorbing states, regularity, and stationary
accumulation.  Section~\ref{sec:conditional-moments} computes exact conditional
moments.  Sections~\ref{sec:lln-concentration} and
\ref{sec:central-limit-theorem} prove concentration, the law of large numbers,
and the finite-horizon central limit theorem.  Section~\ref{sec:invariant-laws}
studies invariant laws and stationary fluctuations.  Section~\ref{sec:examples}
illustrates the theory through Mendelian, neutral, and two-type examples.

\section{The finite-population quadratic Markov chain}
\label{sec:finite-population-chain}

Fix $M\geq 1$.  The state of the population is a vector
$N=(N_1,\ldots,N_d)\in\mathbb N_0^d$, where $N_j$ is the number of individuals
of type $j$.  The total population size is
\[
  |N|_1=\sum_{j=1}^d N_j .
\]
In the fixed-population model the total population size is kept equal to $M$,
so the state space is
\begin{equation}\label{eq:SM-definition}
  S_M
  =
  \{N\in\mathbb N_0^d: |N|_1=M\}.
\end{equation}
This is a finite set with cardinality
\[
  |S_M|=\binom{M+d-1}{d-1},
\]
by the usual stars-and-bars count.  The corresponding empirical state space is
\begin{equation}\label{eq:DeltaM-definition}
  \Delta_d^M
  :=
  \Delta_d\cap M^{-1}\mathbb N_0^d
  =
  \left\{x\in\Delta_d: Mx_j\in\mathbb N_0
  \text{ for every }j\right\}.
\end{equation}
The map $N\mapsto N/M$ is a bijection from $S_M$ onto $\Delta_d^M$.

\begin{definition}
A family
\[
  C=(c_{hk}^j)_{1\leq h,k,j\leq d}
\]
is called a quadratic stochastic tensor if
\begin{equation}\label{eq:tensor-stochasticity}
  c_{hk}^j\geq 0,
  \qquad
  \sum_{j=1}^d c_{hk}^j=1,
  \qquad 1\leq h,k\leq d .
\end{equation}
The associated quadratic map $V:\Delta_d\to\Delta_d$
is defined by
\begin{equation}\label{eq:qso-definition}
  V_j(x)
  =
  \sum_{h,k=1}^d c_{hk}^j x_hx_k,
  \qquad j=1,\ldots,d .
\end{equation}
\end{definition}

No symmetry condition is imposed on the tensor.  Thus, in general,
$c_{hk}^j$ and $c_{kh}^j$ may be different.  If the underlying interaction is
unordered, one may additionally assume $c_{hk}^j=c_{kh}^j$, but this assumption
is not needed for the Markov-chain construction below.

It is evident that if $C$ satisfies \eqref{eq:tensor-stochasticity}, then $V(\Delta_d)\subset \Delta_d$, it means that the map $V$ is stochastic.

Now, using such a quadratic stochastic operator, we can define
the transition kernel.

Namely, for $N,L\in S_M$, define
\begin{equation}\label{eq:KM-definition}
  K_M(N,L)
  :=
  \frac{M!}{L_1!\cdots L_d!}
  \prod_{j=1}^d V_j(N/M)^{L_j} .
\end{equation}
Equivalently, if $p=V(N/M)$, then $K_M(N,\cdot)$ is the multinomial law with
total mass $M$ and category probabilities $p_1,\ldots,p_d$.

\begin{proposition}
\label{prop:well-posedness-kernel}
For every $M\geq 1$, the function $K_M:S_M\times S_M\to[0,1]$ defined by
\eqref{eq:KM-definition} is a Markov transition kernel.  That is,
\[
  K_M(N,L)\geq 0
  \quad\text{for all }N,L\in S_M,
  \qquad
  \sum_{L\in S_M}K_M(N,L)=1
  \quad\text{for every }N\in S_M.
\]
\end{proposition}

\begin{proof}
Fix $N\in S_M$ and set $p=V(N/M)$.  By
\eqref{eq:tensor-stochasticity}--\eqref{eq:qso-definition},
$p\in\Delta_d$.  Hence $p_j\geq 0$ for every $j$,
and the formula \eqref{eq:KM-definition} gives $K_M(N,L)\geq 0$ for every
$L\in S_M$.

It remains to check normalization.  Since $S_M$ consists precisely of the
vectors $L\in\mathbb N_0^d$ satisfying $L_1+\cdots+L_d=M$, the multinomial
theorem gives
\begin{align*}
  \sum_{L\in S_M}K_M(N,L)
  &=
  \sum_{\substack{L_1,\ldots,L_d\geq 0\\ L_1+\cdots+L_d=M}}
  \frac{M!}{L_1!\cdots L_d!}
  \prod_{j=1}^d p_j^{L_j}  \\
  &=
  (p_1+\cdots+p_d)^M
   =1^M
   =1 .
\end{align*}
Thus $K_M$ is a Markov transition kernel on $S_M$.
\end{proof}

\begin{proposition}
\label{prop:chain-construction}
Let $\nu_M$ be a probability measure on $S_M$.  There exists a unique
probability law on paths $(X_0^M,X_1^M,\ldots)$ such that
$X_0^M\sim\nu_M$ and
\[
  \mathbb P\left(X_{n+1}^M=L\mid X_0^M,\ldots,X_n^M\right)
  =
  K_M(X_n^M,L)
\]
for every $n\geq 0$ and every $L\in S_M$.  In particular, $X^M$ is a
time-homogeneous Markov chain on the finite state space $S_M$.
\end{proposition}

\begin{proof}
For every finite path $N_0,\ldots,N_T\in S_M$, define
\[
  \mathbb P\left(X_0^M=N_0,\ldots,X_T^M=N_T\right)
  :=
  \nu_M(N_0)\prod_{n=0}^{T-1}K_M(N_n,N_{n+1}).
\]
Because $K_M$ is a Markov kernel by Proposition
\ref{prop:well-posedness-kernel}, these finite-dimensional distributions are
consistent under summation over the last coordinate.  Since $S_M$ is finite,
they determine a unique probability law on infinite paths.  The displayed
formula immediately implies the stated Markov property.
\end{proof}

For a bounded function $f:S_M\to\mathbb R$, define the transition operator
\begin{equation}\label{eq:transition-operator}
  P_M f(N)
  :=
  \mathbb E\left[f(X_{n+1}^M)\mid X_n^M=N\right]
  =
  \sum_{L\in S_M} f(L)K_M(N,L).
\end{equation}
The operator $P_M$ is linear in the observable $f$, although the dependence of
$K_M(N,L)$ on the present state $N$ is generally nonlinear through the
quadratic map $V(N/M)$.

Let $Y^M(p)$ denote a multinomial random vector with total mass $M$ and
probability vector $p\in\Delta_d$.  Then
\begin{equation}\label{eq:transition-operator-multinomial}
  P_M f(N)
  =
  \mathbb E\left[f\left(Y^M(V(N/M))\right)\right].
\end{equation}
Equivalently, for a bounded function $g:\Delta_d^M\to\mathbb R$, the empirical
transition operator is
\begin{equation}\label{eq:empirical-transition-operator}
  Q_M g(x)
  :=
  \mathbb E\left[
  g\left(\frac1M Y^M(V(x))\right)
  \right],
  \qquad x\in\Delta_d^M .
\end{equation}
Under the bijection $N\leftrightarrow N/M$, the operators $P_M$ and $Q_M$ are
the same transition operator written in population and empirical coordinates.

\subsection*{Biological interpretation and modeling assumptions}
\label{subsec:biological-interpretation}

The coefficient $c_{hk}^j$ is the probability that an ordered pair of types
$(h,k)$ gives rise to type $j$ in the next generation.  Depending on the
biological context, the word ``type'' may mean allele, genotype, phenotype,
cell state, strain, species, behavioural strategy, or cultural trait.  The
normalization \eqref{eq:tensor-stochasticity} says that every parental or
interaction pair produces exactly one offspring type in the finite type space.
If the biological mechanism is insensitive to parental order, one may impose the
additional symmetry $c_{hk}^j=c_{kh}^j$; the present construction does not
require this symmetry, allowing for maternal effects, parent-of-origin effects,
sex-specific roles, or asymmetric interactions.

For a population with empirical composition $x$, the factor $x_hx_k$ is the
probability of drawing the ordered pair $(h,k)$ under random mating or random
pair interaction.  Hence
\[
  V_j(x)=\sum_{h,k=1}^d c_{hk}^j x_hx_k
\]
is the expected frequency of type $j$ among offspring in the infinite-population
limit.  The finite chain replaces this expectation by the random count vector
obtained after drawing $M$ offspring independently from $V(x)$.  Thus
\eqref{eq:KM-definition} is a fixed-size, non-overlapping-generation,
Wright--Fisher-type sampling law whose deterministic mean is the QSO.

The zero pattern of the tensor has a direct biological interpretation.  If
$c_{hk}^j=0$, then parents or interactors of types $h$ and $k$ cannot produce
or transmit type $j$.  For a set $A$ of types currently present, the set
\[
  \Phi(A)=\{j:\exists h,k\in A\text{ with }c_{hk}^j>0\}
\]
is the set of all types that can appear in the next generation.  Therefore the
support graph introduced below records possible appearance, loss, and recovery
of types.  Absorbing monomorphic states correspond to fixation, closed faces
correspond to evolutionarily closed collections of types, and transient support
classes describe compositions from which finite sampling eventually forces a
loss of diversity.

The basic model assumes fixed population size, discrete non-overlapping
generations, random pair sampling, and conditional independence of offspring
given the current empirical composition.  These assumptions are deliberately
minimal and make the stochastic chain a canonical finite-population companion of
$V$.  More elaborate biological mechanisms, such as pair-dependent fertility or
viability selection before sampling, can be incorporated by replacing $V$ with a
normalized weighted quadratic map, for example
\[
  \widetilde V_j(x)
  =
  \frac{\sum_{h,k} w_{hk}c_{hk}^j x_hx_k}
  {\sum_{h,k} w_{hk}x_hx_k},
  \qquad w_{hk}\ge0,
\]
whenever the denominator is positive.  The present paper treats the unweighted
case in order to isolate the finite-population consequences of the QSO tensor
itself.

\section{Structural properties}
\label{sec:structural-properties}

\subsection{Supports and one-step communication}
\label{subsec:supports-communication}

For a vector $x\in\Delta_d$, write
\[
  \operatorname{supp}(x):=\{j: x_j>0\}.
\]
For a population vector $N\in S_M$, write
\[
  \operatorname{supp}(N):=\{j:N_j>0\}.
\]
Thus $\operatorname{supp}(N)=\operatorname{supp}(N/M)$.  For a nonempty set
$A\subset\{1,\ldots,d\}$, define its one-step production set by
\begin{equation}\label{eq:Phi-definition}
  \Phi(A)
  :=
  \left\{
  j\in\{1,\ldots,d\}:
  \text{there exist }h,k\in A\text{ such that }c_{hk}^j>0
  \right\}.
\end{equation}
The set $\Phi(A)$ consists of the types that can be produced with positive
probability by at least one ordered pair of types from $A$.

\begin{proposition}
\label{prop:support-qso}
For every $x\in\Delta_d$,
\begin{equation}\label{eq:support-Vx}
  \operatorname{supp}(V(x))
  =
  \Phi(\operatorname{supp}(x)).
\end{equation}
\end{proposition}

\begin{proof}
Let $A=\operatorname{supp}(x)$.  If $j\notin\Phi(A)$, then
$c_{hk}^j=0$ for every $h,k\in A$.  Since $x_hx_k=0$ whenever at least one of
$h,k$ is outside $A$, we get
\[
  V_j(x)
  =
  \sum_{h,k=1}^d c_{hk}^j x_hx_k
  =
  \sum_{h,k\in A} c_{hk}^j x_hx_k
  =0.
\]
Thus $j\notin\operatorname{supp}(V(x))$.

Conversely, suppose $j\in\Phi(A)$.  Then there exist $h,k\in A$ such that
$c_{hk}^j>0$.  Since $h,k\in A$, we have $x_h>0$ and $x_k>0$.  Therefore the
corresponding term in the sum defining $V_j(x)$ is strictly positive:
\[
  c_{hk}^j x_hx_k>0.
\]
All other terms are nonnegative, so $V_j(x)>0$.  Hence
$j\in\operatorname{supp}(V(x))$.
\end{proof}

\begin{proposition}
\label{prop:one-step-support}
For $N,L\in S_M$,
\begin{equation}\label{eq:one-step-positive-criterion}
  K_M(N,L)>0
  \quad\Longleftrightarrow\quad
  \operatorname{supp}(L)
  \subseteq
  \Phi(\operatorname{supp}(N)).
\end{equation}
Consequently, if $A=\operatorname{supp}(N)$ and $B\subseteq\{1,\ldots,d\}$ is
nonempty, then
\[
  \mathbb P\left(\operatorname{supp}(X_{n+1}^M)=B\mid X_n^M=N\right)>0
\]
if and only if
\[
  B\subseteq\Phi(A)
  \qquad\text{and}\qquad
  |B|\leq M .
\]
\end{proposition}

\begin{proof}
Set $p=V(N/M)$.  By \eqref{eq:KM-definition}, the multinomial coefficient is
strictly positive for every $L\in S_M$.  Hence $K_M(N,L)>0$ if and only if
\[
  \prod_{j=1}^d p_j^{L_j}>0 .
\]
This holds exactly when $p_j>0$ for every $j$ such that $L_j>0$, or
equivalently when
\[
  \operatorname{supp}(L)\subseteq\operatorname{supp}(p).
\]
Since $p=V(N/M)$ and
$\operatorname{supp}(N/M)=\operatorname{supp}(N)$, Proposition
\ref{prop:support-qso} gives
\[
  \operatorname{supp}(p)
  =
  \operatorname{supp}(V(N/M))
  =
  \Phi(\operatorname{supp}(N)).
\]
This proves \eqref{eq:one-step-positive-criterion}.

For the second assertion, the event
$\{\operatorname{supp}(X_{n+1}^M)=B\}$ has positive conditional probability if
and only if there exists at least one $L\in S_M$ with $\operatorname{supp}(L)=B$
and $K_M(N,L)>0$.  Such an $L$ exists precisely when $B$ is nonempty and
$|B|\leq M$.  By the first part, it then has positive transition probability
precisely when $B\subseteq\Phi(A)$.
\end{proof}

\subsection{Faces and boundary invariance}
\label{subsec:faces-boundary-invariance}

For a nonempty subset $A\subset\{1,\ldots,d\}$, define the face
\begin{equation}\label{eq:DeltaA-definition}
  \Delta_A
  :=
  \{x\in\Delta_d: x_j=0\text{ for every }j\notin A\}
\end{equation}
and the corresponding finite population subset
\begin{equation}\label{eq:SMA-definition}
  S_{M,A}
  :=
  \{N\in S_M: N_j=0\text{ for every }j\notin A\}.
\end{equation}
Thus $S_{M,A}$ is the set of populations in which only types from $A$ are
present.

\begin{proposition}
\label{prop:invariant-faces}
For a nonempty set $A\subset\{1,\ldots,d\}$, the following conditions are
equivalent:
\begin{enumerate}[label=(\alph*)]
\item $V(\Delta_A)\subseteq\Delta_A$.
\item $\Phi(A)\subseteq A$.
\item
\begin{equation}\label{eq:invariant-face-condition}
  c_{hk}^j=0
  \qquad
  \text{for every }h,k\in A\text{ and every }j\notin A .
\end{equation}
\end{enumerate}
If these equivalent conditions hold, then $S_{M,A}$ is a closed subset for the
Markov chain $X^M$, that is,
\[
  \mathbb P\left(X_{n+1}^M\in S_{M,A}\mid X_n^M=N\right)=1
  \qquad\text{for every }N\in S_{M,A}.
\]
\end{proposition}

\begin{proof}
First, condition (b) is equivalent to condition (c) by the definition of
$\Phi(A)$.  Indeed, $\Phi(A)\subseteq A$ means that no type $j\notin A$ can be
produced by an ordered pair $(h,k)$ with $h,k\in A$, which is exactly
\eqref{eq:invariant-face-condition}.

We now prove the equivalence between (a) and (c).  Let $x\in\Delta_A$.  Then
$x_h=0$ for $h\notin A$, and therefore, for $j\notin A$,
\begin{equation}\label{eq:Vj-on-face}
  V_j(x)
  =
  \sum_{h,k\in A} c_{hk}^j x_hx_k .
\end{equation}
If \eqref{eq:invariant-face-condition} holds, then the right-hand side of
\eqref{eq:Vj-on-face} is zero for every $j\notin A$.  Hence $V(x)$ has no mass
outside $A$, and so $V(x)\in\Delta_A$.  Thus $V(\Delta_A)\subseteq\Delta_A$.

Conversely, suppose \eqref{eq:invariant-face-condition} fails.  Then there
exist $h,k\in A$ and $j\notin A$ such that $c_{hk}^j>0$.  If $h=k$, choose
$x\in\Delta_A$ by setting $x_h=1$ and all other coordinates equal to zero.  Then
\[
  V_j(x)\geq c_{hh}^j x_h^2=c_{hh}^j>0,
\]
so $V(x)\notin\Delta_A$.  If $h\neq k$, choose $x\in\Delta_A$ by setting
$x_h=x_k=1/2$ and all other coordinates equal to zero.  Then
\[
  V_j(x)\geq c_{hk}^j x_hx_k=\frac14 c_{hk}^j>0,
\]
again implying $V(x)\notin\Delta_A$.  Therefore $V(\Delta_A)\subseteq\Delta_A$
can hold only if \eqref{eq:invariant-face-condition} holds.

Finally, assume the equivalent conditions hold and let $N\in S_{M,A}$.  Then
$N/M\in\Delta_A$, so $V(N/M)\in\Delta_A$.  Therefore
$V_j(N/M)=0$ for every $j\notin A$.  Under the multinomial transition, no
coordinate with zero category probability can receive positive mass.  Hence
$X_{n+1}^M\in S_{M,A}$ almost surely, conditional on $X_n^M=N$.  This proves
that $S_{M,A}$ is closed.
\end{proof}

\begin{remark}
If $A$ satisfies $\Phi(A)\subseteq A$, then once all types outside $A$ are
absent, they can never reappear.  Thus invariant faces describe absorbing
extinction regimes.  If $\Phi(A)$ is not contained in $A$, then some type
outside $A$ can be produced by interactions among types in $A$, and the
corresponding boundary face is not invariant.
\end{remark}

\subsection{A simple irreducibility and aperiodicity condition}
\label{subsec:irreducibility-aperiodicity}

The preceding support criterion gives a convenient sufficient condition for the
finite chain to have a single communication class.

\begin{proposition}
\label{prop:strict-positivity-irreducibility}
Assume that
\begin{equation}\label{eq:uniform-positive-tensor}
  c_{hk}^j>0
  \qquad
  \text{for all }1\leq h,k,j\leq d .
\end{equation}
Then, for every $M\geq 1$, the Markov chain $X^M$ on $S_M$ is irreducible and
aperiodic.
\end{proposition}

\begin{proof}
Let $x\in\Delta_d$ and fix $j\in\{1,\ldots,d\}$.  Since $x\in\Delta_d$, there
exists at least one index $a$ such that $x_a>0$.  By the strict positivity
assumption,
\[
  c_{aa}^j>0.
\]
Therefore
\[
  V_j(x)
  =
  \sum_{h,k=1}^d c_{hk}^j x_hx_k
  \geq
  c_{aa}^j x_a^2
  >0 .
\]
Thus $V_j(x)>0$ for every $x\in\Delta_d$ and every $j$.

Now fix arbitrary $N,L\in S_M$.  With $p=V(N/M)$, the preceding paragraph shows
that $p_j>0$ for every $j$.  Hence
\[
  K_M(N,L)
  =
  \frac{M!}{L_1!\cdots L_d!}
  \prod_{j=1}^d p_j^{L_j}
  >0 .
\]
Therefore every state can be reached from every other state in one step.  The
chain is irreducible.

Moreover, taking $L=N$ gives $K_M(N,N)>0$ for every $N\in S_M$.  Hence every
state has a positive self-loop.  In an irreducible finite Markov chain, the
existence of a self-loop at one state implies aperiodicity; here every state has
one.  Therefore the chain is aperiodic.
\end{proof}

\begin{remark}
Condition \eqref{eq:uniform-positive-tensor} is stronger than necessary.  The
one-step communication relation is given by Proposition
\ref{prop:one-step-support}, and the resulting support-level reachability is summarized in Theorem
\ref{thm:full-communication-classes}.  Thus weaker irreducibility assumptions can be
formulated in terms of the directed support graph generated by $A\mapsto\Phi(A)$.  The
strict positivity assumption is often convenient because it immediately gives
$K_M(N,L)>0$ for all $N,L\in S_M$ and hence yields a unique invariant law for
the finite chain.
\end{remark}

\subsection{Communication classes via the support graph}
\label{subsec:communication-classes-support-graph}

The one-step support criterion can be iterated to obtain the full recurrent and
transient decomposition of the finite chain.  This is particularly useful in
biological applications, because it separates two questions that are often
confused: whether a deterministic face is invariant, and whether a finite
population can move between, lose, or recover particular sets of types.

For $M\ge1$, let
\[
  \mathscr S_M=
  \{A\subseteq\{1,\ldots,d\}:1\le |A|\le M\}
\]
be the family of supports that can occur in a population of size $M$.  For
$A\in\mathscr S_M$, define the exact-support set
\[
  S_M^{=A}=
  \{N\in S_M:\supp(N)=A\}.
\]
The set $S_M^{=A}$ is nonempty precisely because $A\in\mathscr S_M$.  Define the
directed support graph
\[
  \mathscr G_M=(\mathscr S_M,\Rightarrow_M)
\]
by
\begin{equation}\label{eq:support-graph-edge}
  A\Rightarrow_M B
  \quad\Longleftrightarrow\quad
  \varnothing\neq B\subseteq \Phi(A),
  \qquad |B|\le M .
\end{equation}
Thus, after one generation, a multinomial sample may realize any nonempty
sub-support of the type set that can be produced from $A$, provided that the
sub-support has at most $M$ elements.  We write $A\Rightarrow_M^n B$ for the
existence of a directed path of length $n$ from $A$ to $B$, and
$A\Rightarrow_M^+B$ for reachability by a path of positive length.

\begin{theorem}
\label{thm:full-communication-classes}
Let $M\ge1$.  For $N,L\in S_M$ and $n\ge1$,
\[
  K_M^n(N,L)>0
\]
if and only if
\[
  \supp(N)\Rightarrow_M^n\supp(L).
\]
Equivalently, there exist supports
$A_0,A_1,\ldots,A_n\in\mathscr S_M$ such that
\[
  A_0=\supp(N),\qquad A_n=\supp(L),\qquad
  A_r\Rightarrow_M A_{r+1}\quad(0\le r<n).
\]
Consequently,
\[
  N\leadsto L
\]
if and only if either $N=L$ or
\[
  \supp(N)\Rightarrow_M^+\supp(L).
\]
Moreover,
\[
  N\leftrightarrow L
\]
if and only if either $N=L$ or
\[
  \supp(N)\Rightarrow_M^+\supp(L)
  \quad\text{and}\quad
  \supp(L)\Rightarrow_M^+\supp(N).
\]

Let $\mathscr C$ be a strongly connected component of $\mathscr G_M$ and set
\[
  S_M(\mathscr C)=\bigcup_{A\in\mathscr C}S_M^{=A}.
\]
If $\mathscr C$ contains a directed cycle, equivalently if either
$|\mathscr C|>1$ or $\mathscr C=\{A\}$ with $A\Rightarrow_M A$, then
$S_M(\mathscr C)$ is one communication class of the population chain.  If
$\mathscr C=\{A\}$ and $A\not\Rightarrow_M A$, then each state in $S_M^{=A}$ is
a singleton communication class.

The closed communication classes are exactly the communication classes
associated with terminal strongly connected components of $\mathscr G_M$, that
is, components from which no edge leaves.  All nonclosed communication classes
are transient.
\end{theorem}

\begin{proof}
The assertion for $n=1$ is Proposition~\ref{prop:one-step-support}, because
$K_M(N,L)>0$ if and only if
\[
  \supp(L)\subseteq \Phi(\supp(N)),
\]
which is exactly $\supp(N)\Rightarrow_M\supp(L)$.

Assume $n\ge2$.  If $K_M^n(N,L)>0$, then there exist states
$N_1,\ldots,N_{n-1}\in S_M$ such that
\[
  K_M(N,N_1)K_M(N_1,N_2)\cdots K_M(N_{n-1},L)>0.
\]
Applying the one-step criterion to each factor gives the directed support path
\[
  \supp(N)\Rightarrow_M\supp(N_1)\Rightarrow_M\cdots
  \Rightarrow_M\supp(N_{n-1})\Rightarrow_M\supp(L).
\]
Conversely, suppose $A_0,\ldots,A_n$ is such a directed support path with
$A_0=\supp(N)$ and $A_n=\supp(L)$.  For $1\le r\le n-1$, choose any
$N_r\in S_M^{=A_r}$, and set $N_0=N$, $N_n=L$.  Since
$A_{r+1}\subseteq\Phi(A_r)$, Proposition~\ref{prop:one-step-support} gives
$K_M(N_r,N_{r+1})>0$ for every $r$.  Hence $K_M^n(N,L)>0$.

The reachability and communication statements follow by allowing paths of
positive length and remembering that every state reaches itself in zero steps.
The description of communication classes is the standard strongly connected
component decomposition applied to the support graph, together with the fact
that two distinct population states with the same support $A$ communicate
precisely when $A$ lies on a positive-length directed cycle.  A communication
class is closed exactly when no one-step transition can leave the corresponding
support component.  In a finite Markov chain, every nonclosed communication
class is transient.
\end{proof}

\begin{corollary}
\label{cor:irreducibility-period-support-graph}
The finite-population chain on $S_M$ is irreducible if and only if the support
graph $\mathscr G_M$ is strongly connected.  If $\mathscr C$ is a strongly
connected component containing a directed cycle, then the period of the
corresponding population communication class is
\[
  \gcd\{n\ge1:A\Rightarrow_M^n A\},
\]
where $A$ is any support in $\mathscr C$; this value is independent of the
choice of $A$.  In particular, the class is aperiodic if some
$A\in\mathscr C$ satisfies $A\subseteq\Phi(A)$.
\end{corollary}

\begin{proof}
Irreducibility of the population chain is exactly mutual reachability of all
population states, and Theorem~\ref{thm:full-communication-classes} translates
this into mutual reachability of all supports.  The period formula is the usual
period formula for a strongly connected directed graph, transported to the
population chain by the same theorem.  If $A\subseteq\Phi(A)$, then
$A\Rightarrow_M A$, giving a cycle of length one and hence period one.
\end{proof}

\begin{corollary}
\label{cor:closed-finite-population-faces}
Let $D\subseteq\{1,\ldots,d\}$ and define
\[
  S_{M,\le D}=\{N\in S_M:\supp(N)\subseteq D\}.
\]
Then $S_{M,\le D}$ is closed for the finite-population chain if and only if
\[
  \Phi(A)\subseteq D
\]
for every $A\in\mathscr S_M$ with $A\subseteq D$.
If $M\ge2$, this condition is equivalent to
\[
  c_{hk}^j=0
  \qquad h,k\in D,\quad j\notin D,
\]
or equivalently to $V(\Delta_D)\subseteq\Delta_D$.
For $M=1$, only the diagonal conditions $c_{ii}^j=0$ for $i\in D$ and
$j\notin D$ are needed, because mixed parental pairs cannot occur in a
single-individual population.
\end{corollary}

\begin{proof}
The set $S_{M,\le D}$ is closed if and only if every one-step transition from a
support $A\subseteq D$ has support still contained in $D$.  By Proposition
\ref{prop:one-step-support}, the possible next supports are precisely the
nonempty subsets of $\Phi(A)$ having cardinality at most $M$.  This proves the
first assertion.  If $M\ge2$, the supports $\{h,k\}\subseteq D$ are admissible
for all $h,k\in D$, including $h\ne k$, and the condition becomes exactly the
absence of offspring types outside $D$ from pairs inside $D$.  This is the same
as the deterministic face condition in Proposition~\ref{prop:invariant-faces}.
For $M=1$, admissible supports are singletons, so only pairs $(i,i)$ are tested.
\end{proof}

\begin{corollary}
\label{cor:absorbing-states}
A state $N\in S_M$ is absorbing if and only if
\[
  N=Me_i
\]
for some $i\in\{1,\ldots,d\}$ and
\[
  c_{ii}^i=1.
\]
Equivalently, $\Phi(\{i\})=\{i\}$.  Thus absorbing states are precisely
monomorphic populations whose type can reproduce only itself.
\end{corollary}

\begin{proof}
If $N$ is absorbing, then $K_M(N,N)=1$.  The support of the next generation must
therefore equal $\supp(N)$ with probability one.  If $\supp(N)$ contained two or
more types, multinomial sampling with any probability vector supported on
$\supp(N)$ would assign positive probability to at least one different count
vector with support contained in $\supp(N)$; hence $N$ must be monomorphic,
$N=Me_i$.  Such a state is absorbing exactly when
$V(e_i)=e_i$, which is equivalent to $c_{ii}^i=1$ and to
$\Phi(\{i\})=\{i\}$.
\end{proof}

\begin{corollary}
\label{cor:volterra-communication}
Suppose $V$ is Volterra, that is,
\[
  c_{hk}^j=0
  \qquad\text{unless }j\in\{h,k\}.
\]
Then $\Phi(A)=A$ for every nonempty $A$, and
\[
  A\Rightarrow_M B
  \quad\Longleftrightarrow\quad
  \varnothing\neq B\subseteq A,
  \qquad |B|\le M .
\]
Thus the exact-support sets $S_M^{=A}$ are communication classes.  The only
closed classes are the monomorphic absorbing states $\{Me_i\}$, and all
mixed-support classes are transient.
\end{corollary}

\begin{proof}
The Volterra condition implies that no offspring type outside the parental
support can be produced, so $\Phi(A)\subseteq A$.  For every $i\in A$, the
diagonal pair $(i,i)$ can produce only type $i$; by stochasticity,
$c_{ii}^i=1$.  Hence every type already present in $A$ belongs to $\Phi(A)$,
and $\Phi(A)=A$.  The edge relation follows from the definition of
$\Rightarrow_M$.  Since support can only decrease, two supports communicate only
when they are equal.  From any mixed support $A$ one can move with positive
probability to a proper nonempty subset by failing to sample at least one type,
so $S_M^{=A}$ is not closed when $|A|>1$.  Singleton supports are absorbing by
Corollary~\ref{cor:absorbing-states}.
\end{proof}

\begin{remark}
The support graph describes finite-population accessibility rather than only
deterministic invariance.  A type $j$ can be recovered from a population with
present-type set $A$ only if $j\in\Phi(A)$.  In Volterra heredity, no new type is
ever produced once absent, so finite sampling ultimately drives the population
toward monomorphic fixation even when the deterministic Volterra QSO preserves
interior supports.  This illustrates why the finite-population chain contains
biological information not visible from the deterministic orbit alone.
\end{remark}

\subsection{Regular QSOs and stationary accumulation}

We recall that a quadratic stochastic operator \(V:\Delta_d\to\Delta_d\) is
\textit{regular}, if for every \(x\in\Delta_d\) the limit
\[
\Pi(x):=\lim_{n\to\infty}V^n(x)
\]
exists. Then
\[
\Pi(x)\in \operatorname{Fix}(V)
\qquad\text{for every }x\in\Delta_d.
\]

\begin{proposition}
\label{prop:regularity-stationary-limits}
Assume that $V$ is regular.
Let \(\pi_M\) be an invariant probability measure of the finite-population
chain on \(S_M\), viewed as a probability measure on \(\Delta_d\)
through the embedding \(N\mapsto N/M\). If
\[
\pi_{M_k}\Rightarrow \mu
\]
along some subsequence, then
\[
\mu\bigl(\operatorname{Fix}(V)\bigr)=1.
\]
In particular, if \(V\) has a unique fixed point \(r\), then
\[
\pi_M\Rightarrow \delta_r
\]
for every sequence of invariant laws \((\pi_M)\).
\end{proposition}

\begin{proof}
Since \(V\) is continuous and \(V^n(x)\to \Pi(x)\), we have
\[
V(\Pi(x))
=
V\left(\lim_{n\to\infty}V^n(x)\right)
=
\lim_{n\to\infty}V^{n+1}(x)
=
\Pi(x).
\]
Thus \(\Pi(x)\in\operatorname{Fix}(V)\).

By Theorem~\ref{thm:stationary-limits-are-deterministically-invariant}, every weak subsequential limit
\(\mu\) of invariant laws satisfies
\[
V_\#\mu=\mu.
\]
Hence, for every bounded continuous function \(f\),
\[
\int_{\Delta_d} f(x)\,\mu(dx)
=
\int_{\Delta_d} f(V^n(x))\,\mu(dx)
\qquad\text{for all }n\ge1.
\]
Letting \(n\to\infty\) and using dominated convergence gives
\[
\int_{\Delta_d} f(x)\,\mu(dx)
=
\int_{\Delta_d} f(\Pi(x))\,\mu(dx).
\]
Therefore \(\mu=\Pi_\#\mu\). Since \(\Pi(x)\in\operatorname{Fix}(V)\) for
all \(x\), it follows that
\[
\mu\bigl(\operatorname{Fix}(V)\bigr)=1.
\]
If \(\operatorname{Fix}(V)=\{r\}\), then necessarily \(\mu=\delta_r\). Since
every subsequential limit is \(\delta_r\), the whole sequence converges to
\(\delta_r\).
\end{proof}

\begin{remark}
Regularity of \(V\) is a deterministic macroscopic convergence property.  It
does not imply that the finite-population chain is irreducible, aperiodic, or
pathwise convergent.  The communication classes of the finite chain are instead
determined by the support graph
\[
A\Rightarrow_M B
\quad\Longleftrightarrow\quad
\varnothing\neq B\subseteq \Phi(A),\qquad |B|\le M.
\]
Thus regularity controls the possible large-population stationary accumulation
sets, while the support graph controls finite-\(M\) recurrence, absorption and
communication.
\end{remark}

\paragraph{Biological interpretation.}
The communication-class decomposition gives a finite-population description of
which biological types can appear, disappear, and be recovered under the
heredity mechanism.  The directed support graph records only the zero--positive
pattern of the heredity tensor: an edge \(A\Rightarrow_M B\) means that, from a
population containing exactly the types in \(A\), one generation of reproduction
and sampling can produce a population whose set of surviving types is exactly
\(B\).  Thus the graph separates biologically possible transitions from
biologically forbidden ones.  A type may be genetically or reproductively
accessible from \(A\), but still fail to appear in a finite sample of size
\(M\); this is the mechanism by which finite populations can lose rare types
even when those types have positive deterministic offspring frequency.

Closed communication classes have a direct evolutionary meaning.  Once the
finite population enters a terminal support component, no type outside that
component can be regenerated by the allowed parent-pair productions, and the
population remains inside the corresponding hereditary class forever.  All
nonterminal support classes are transient: they describe temporary mixtures of
types that may occur along the evolutionary history but cannot represent the
ultimate finite-population recurrent regime.  In particular, absorbing
monomorphic classes correspond to fixation, while larger closed classes
correspond to persistent stochastic variation among a biologically closed
collection of types.  The theorem therefore translates the algebraic heredity
rules \(c_{hk}^j\) into concrete predictions about fixation, irreversible loss
of diversity, and recovery or non-recovery of biological types.

\section{Conditional moments}
\label{sec:conditional-moments}

Throughout this section the population size $M\geq 1$ is fixed.  Let, as before,
\[
S_M:=\left\{N=(N_1,\ldots,N_d)\in \mathbb N_0^d:\ |N|:=\sum_{j=1}^d N_j=M\right\},
\qquad
\Delta_d:=\left\{x\in[0,1]^d:\sum_{j=1}^d x_j=1\right\},
\]
and put
\[
x(N):=\frac{N}{M}\in\Delta_d.
\]

We consider the Markov chain $(X_n^M)_{n\geq0}$ on $S_M$ with transition kernel
\begin{equation}
\label{eq:multinomial-kernel}
K_M(N,L)
:=
\mathbb P(X_{n+1}^M=L\mid X_n^M=N)
=
\frac{M!}{L_1!\cdots L_d!}
\prod_{j=1}^d V_j(x(N))^{L_j},
\qquad L\in S_M,
\end{equation}
with the usual convention $0^0=1$.  Equivalently,
\begin{equation}
\label{eq:conditional-multinomial}
X_{n+1}^M\mid X_n^M=N
\sim
\mathrm{Multinomial}\left(M,V(x(N))\right).
\end{equation}
Let
\[
x_n^M:=\frac{X_n^M}{M},
\qquad
\mathcal F_n^M:=\sigma(X_0^M,\ldots,X_n^M),
\qquad
p_n:=V(x_n^M).
\]
Since the chain is Markovian, conditioning on $\mathcal F_n^M$ is equivalent, for the next step, to conditioning on $X_n^M$.

\begin{proposition}
\label{prop:factorial-moments}
For $z=(z_1,\ldots,z_d)\in\mathbb R^d$,
\begin{equation}
\label{eq:conditional-pgf}
\mathbb E\left[\prod_{j=1}^d z_j^{X_{n+1}^{M,j}}\,\middle|\,\mathcal F_n^M\right]
=
\left(\sum_{j=1}^d p_{n,j}z_j\right)^M.
\end{equation}
Consequently, for every multi-index $\alpha=(\alpha_1,\ldots,\alpha_d)\in\mathbb N_0^d$ with $|\alpha|:=\alpha_1+\cdots+\alpha_d\leq M$,
\begin{equation}
\label{eq:factorial-moment-formula}
\mathbb E\left[
\prod_{j=1}^d (X_{n+1}^{M,j})_{\alpha_j}
\,\middle|\,\mathcal F_n^M
\right]
=
(M)_{|\alpha|}\prod_{j=1}^d p_{n,j}^{\alpha_j},
\end{equation}
where
\[
(r)_m:=r(r-1)\cdots(r-m+1),
\qquad (r)_0:=1,
\]
denotes the falling factorial.  If $|\alpha|>M$, the left-hand side is zero.
\end{proposition}

\begin{proof}
Conditionally on $\mathcal F_n^M$, the vector $X_{n+1}^M$ has the multinomial law \eqref{eq:conditional-multinomial}.  Therefore
\[
\begin{aligned}
\mathbb E\left[\prod_{j=1}^d z_j^{X_{n+1}^{M,j}}\,\middle|\,\mathcal F_n^M\right]
&=
\sum_{L\in S_M}
\frac{M!}{L_1!\cdots L_d!}
\prod_{j=1}^d (p_{n,j}z_j)^{L_j} \\
&=
\left(\sum_{j=1}^d p_{n,j}z_j\right)^M,
\end{aligned}
\]
by the multinomial theorem.  Differentiating \eqref{eq:conditional-pgf} $\alpha_j$ times with respect to $z_j$, $j=1,\ldots,d$, and evaluating at $z_1=\cdots=z_d=1$, gives
\[
\left.
\frac{\partial^{|\alpha|}}{\partial z_1^{\alpha_1}\cdots \partial z_d^{\alpha_d}}
\left(\sum_{j=1}^d p_{n,j}z_j\right)^M
\right|_{z=(1,\ldots,1)}
=
(M)_{|\alpha|}\prod_{j=1}^d p_{n,j}^{\alpha_j},
\]
because $\sum_jp_{n,j}=1$.  The same derivative applied to the left-hand side equals
\[
\mathbb E\left[
\prod_{j=1}^d (X_{n+1}^{M,j})_{\alpha_j}
\,\middle|\,\mathcal F_n^M
\right],
\]
which proves \eqref{eq:factorial-moment-formula}.  If $|\alpha|>M$, at least one more individual is being selected than the population contains, so the corresponding factorial moment is zero.
\end{proof}

\begin{corollary}
\label{cor:first-moments}
For every $j=1,\ldots,d$,
\begin{equation}
\label{eq:first-moment-counts}
\mathbb E\left[X_{n+1}^{M,j}\mid\mathcal F_n^M\right]
=
M p_{n,j}
=
M V_j(x_n^M).
\end{equation}
Equivalently,
\begin{equation}
\label{eq:first-moment-proportions}
\mathbb E\left[x_{n+1}^{M,j}\mid\mathcal F_n^M\right]
=
V_j(x_n^M).
\end{equation}
In vector form,
\begin{equation}
\label{eq:conditional-drift}
\mathbb E\left[x_{n+1}^M\mid\mathcal F_n^M\right]
=
V(x_n^M),
\qquad
\mathbb E\left[x_{n+1}^M-x_n^M\mid\mathcal F_n^M\right]
=
V(x_n^M)-x_n^M.
\end{equation}
\end{corollary}

\begin{proof}
Take $\alpha=e_j$ in \eqref{eq:factorial-moment-formula}, where $e_j$ is the $j$th coordinate vector.  Since $(X_{n+1}^{M,j})_1=X_{n+1}^{M,j}$, we obtain
\[
\mathbb E[X_{n+1}^{M,j}\mid\mathcal F_n^M]
=(M)_1p_{n,j}=Mp_{n,j}.
\]
Dividing by $M$ gives \eqref{eq:first-moment-proportions}.  The vector identities in \eqref{eq:conditional-drift} follow componentwise.
\end{proof}

\begin{remark}
The identity \eqref{eq:first-moment-proportions} is the basic link between the stochastic process and the quadratic deterministic dynamics.  The process $x_n^M$ is not, in general, a martingale.  Rather,
\[
U_{n+1}^M:=x_{n+1}^M-V(x_n^M)
\]
is a martingale difference sequence with respect to $(\mathcal F_n^M)_{n\geq0}$:
\[
\mathbb E[U_{n+1}^M\mid\mathcal F_n^M]=0.
\]
Thus the stochastic recursion may be written as
\begin{equation}
\label{eq:moment-stochastic-recursion}
x_{n+1}^M=V(x_n^M)+U_{n+1}^M.
\end{equation}
The random term $U_{n+1}^M$ has size of order $M^{-1/2}$, as shown below.
\end{remark}

\begin{proposition}
\label{prop:second-moments}
For $i,j\in\{1,\ldots,d\}$,
\begin{equation}
\label{eq:second-moment-counts}
\mathbb E\left[X_{n+1}^{M,i}X_{n+1}^{M,j}\mid\mathcal F_n^M\right]
=
M(M-1)p_{n,i}p_{n,j}+M\delta_{ij}p_{n,i},
\end{equation}
where $\delta_{ij}$ is Kronecker's delta.  Consequently,
\begin{equation}
\label{eq:second-moment-proportions}
\mathbb E\left[x_{n+1}^{M,i}x_{n+1}^{M,j}\mid\mathcal F_n^M\right]
=
p_{n,i}p_{n,j}
+
\frac1M\left(\delta_{ij}p_{n,i}-p_{n,i}p_{n,j}\right).
\end{equation}
Equivalently,
\begin{equation}
\label{eq:conditional-covariance-counts}
\operatorname{Cov}\left(X_{n+1}^{M,i},X_{n+1}^{M,j}\mid\mathcal F_n^M\right)
=
M\left(\delta_{ij}p_{n,i}-p_{n,i}p_{n,j}\right),
\end{equation}
and
\begin{equation}
\label{eq:conditional-covariance-proportions}
\operatorname{Cov}\left(x_{n+1}^{M,i},x_{n+1}^{M,j}\mid\mathcal F_n^M\right)
=
\frac1M\left(\delta_{ij}p_{n,i}-p_{n,i}p_{n,j}\right).
\end{equation}
In matrix form,
\begin{equation}
\label{eq:covariance-matrix}
\operatorname{Cov}\left(x_{n+1}^M\mid\mathcal F_n^M\right)
=
\frac1M\Sigma(p_n),
\qquad
\Sigma(p):=\operatorname{diag}(p)-pp^{\mathsf T}.
\end{equation}
\end{proposition}

\begin{proof}
First suppose $i\neq j$.  Taking $\alpha=e_i+e_j$ in Proposition \ref{prop:factorial-moments} gives
\[
\mathbb E[X_{n+1}^{M,i}X_{n+1}^{M,j}\mid\mathcal F_n^M]
=
(M)_2p_{n,i}p_{n,j}
=
M(M-1)p_{n,i}p_{n,j}.
\]
Now suppose $i=j$.  Taking $\alpha=2e_i$ yields
\[
\mathbb E[(X_{n+1}^{M,i})_2\mid\mathcal F_n^M]
=
M(M-1)p_{n,i}^2.
\]
Since
\[
(X_{n+1}^{M,i})^2=(X_{n+1}^{M,i})_2+X_{n+1}^{M,i},
\]
and since the first moment is $Mp_{n,i}$, we obtain
\[
\mathbb E[(X_{n+1}^{M,i})^2\mid\mathcal F_n^M]
=
M(M-1)p_{n,i}^2+Mp_{n,i}.
\]
The two cases are combined in \eqref{eq:second-moment-counts}.  Dividing \eqref{eq:second-moment-counts} by $M^2$ gives \eqref{eq:second-moment-proportions}.

Finally, using \eqref{eq:first-moment-counts},
\[
\begin{aligned}
\operatorname{Cov}(X_{n+1}^{M,i},X_{n+1}^{M,j}\mid\mathcal F_n^M)
&=
\mathbb E[X_{n+1}^{M,i}X_{n+1}^{M,j}\mid\mathcal F_n^M]
-
\mathbb E[X_{n+1}^{M,i}\mid\mathcal F_n^M]
\mathbb E[X_{n+1}^{M,j}\mid\mathcal F_n^M] \\
&=
M(M-1)p_{n,i}p_{n,j}+M\delta_{ij}p_{n,i}-M^2p_{n,i}p_{n,j} \\
&=
M(\delta_{ij}p_{n,i}-p_{n,i}p_{n,j}).
\end{aligned}
\]
Dividing by $M^2$ gives the covariance of the empirical proportions.  This proves the proposition.
\end{proof}

\begin{remark}
The matrix $\Sigma(p)=\operatorname{diag}(p)-pp^{\mathsf T}$ is positive semidefinite and satisfies
\[
\Sigma(p)\mathbf 1=0,
\qquad \mathbf 1=(1,\ldots,1)^{\mathsf T}.
\]
Indeed, for any $a\in\mathbb R^d$,
\[
a^{\mathsf T}\Sigma(p)a
=
\sum_{j=1}^d p_j a_j^2-
\left(\sum_{j=1}^d p_j a_j\right)^2
=
\sum_{j=1}^d p_j\left(a_j-\sum_{\ell=1}^d p_\ell a_\ell\right)^2
\geq 0.
\]
The identity $\Sigma(p)\mathbf 1=0$ reflects the constraint $\sum_j x_{n+1}^{M,j}=1$.
\end{remark}

\begin{corollary}
\label{cor:noise-size}
Let
\[
U_{n+1}^M:=x_{n+1}^M-V(x_n^M).
\]
Then
\begin{equation}
\label{eq:noise-second-moment}
\mathbb E\left[U_{n+1}^M\mid\mathcal F_n^M\right]=0,
\qquad
\mathbb E\left[U_{n+1}^M(U_{n+1}^M)^{\mathsf T}\mid\mathcal F_n^M\right]
=
\frac1M\Sigma(p_n).
\end{equation}
In particular,
\begin{equation}
\label{eq:noise-euclidean-bound}
\mathbb E\left[\|U_{n+1}^M\|_2^2\mid\mathcal F_n^M\right]
=
\frac1M\left(1-\sum_{j=1}^d p_{n,j}^2\right)
\leq \frac1M.
\end{equation}
\end{corollary}

\begin{proof}
The zero conditional mean follows from Corollary \ref{cor:first-moments}.  The covariance identity is exactly \eqref{eq:covariance-matrix}.  Taking the trace gives
\[
\mathbb E[\|U_{n+1}^M\|_2^2\mid\mathcal F_n^M]
=
\operatorname{tr}\left(\frac1M\Sigma(p_n)\right)
=
\frac1M\left(\sum_{j=1}^d p_{n,j}-\sum_{j=1}^d p_{n,j}^2\right)
=
\frac1M\left(1-\sum_{j=1}^d p_{n,j}^2\right).
\]
The final inequality follows because $\sum_jp_{n,j}^2\geq0$.
\end{proof}

\begin{proposition}
\label{prop:pair-observables}
Assume $M\geq2$.  For $i,j\in\{1,\ldots,d\}$ define the ordered-pair empirical observable
\begin{equation}
\label{eq:ordered-pair-observable}
\Pi_{ij}(N):=
\frac{N_i(N_j-\delta_{ij})}{M(M-1)},
\qquad N\in S_M.
\end{equation}
Then
\begin{equation}
\label{eq:pair-observable-expectation}
\mathbb E\left[\Pi_{ij}(X_{n+1}^M)\mid\mathcal F_n^M\right]
=
p_{n,i}p_{n,j}
=
V_i(x_n^M)V_j(x_n^M).
\end{equation}
Consequently, for every matrix $A=(A_{ij})_{1\leq i,j\leq d}$,
\begin{equation}
\label{eq:quadratic-observable-without-replacement}
\mathbb E\left[
\sum_{i,j=1}^d A_{ij}\Pi_{ij}(X_{n+1}^M)
\,\middle|\,\mathcal F_n^M
\right]
=
\sum_{i,j=1}^d A_{ij}V_i(x_n^M)V_j(x_n^M).
\end{equation}
By contrast, for the product of empirical proportions one has the finite-population correction
\begin{equation}
\label{eq:quadratic-observable-with-replacement}
\mathbb E\left[
\sum_{i,j=1}^d A_{ij}x_{n+1}^{M,i}x_{n+1}^{M,j}
\,\middle|\,\mathcal F_n^M
\right]
=
\sum_{i,j=1}^d A_{ij}p_{n,i}p_{n,j}
+
\frac1M\left(
\sum_{i=1}^d A_{ii}p_{n,i}
-
\sum_{i,j=1}^d A_{ij}p_{n,i}p_{n,j}
\right).
\end{equation}
\end{proposition}

\begin{proof}
If $i\neq j$, then
\[
\Pi_{ij}(X_{n+1}^M)=\frac{X_{n+1}^{M,i}X_{n+1}^{M,j}}{M(M-1)}.
\]
Using \eqref{eq:second-moment-counts} with $i\neq j$ gives
\[
\mathbb E[\Pi_{ij}(X_{n+1}^M)\mid\mathcal F_n^M]
=
\frac{M(M-1)p_{n,i}p_{n,j}}{M(M-1)}
=
p_{n,i}p_{n,j}.
\]
If $i=j$, then
\[
\Pi_{ii}(X_{n+1}^M)=\frac{(X_{n+1}^{M,i})_2}{M(M-1)}.
\]
By Proposition \ref{prop:factorial-moments},
\[
\mathbb E[(X_{n+1}^{M,i})_2\mid\mathcal F_n^M]
=M(M-1)p_{n,i}^2,
\]
and hence again
\[
\mathbb E[\Pi_{ii}(X_{n+1}^M)\mid\mathcal F_n^M]=p_{n,i}^2.
\]
This proves \eqref{eq:pair-observable-expectation}.  Summing against $A_{ij}$ proves \eqref{eq:quadratic-observable-without-replacement}.  Formula \eqref{eq:quadratic-observable-with-replacement} follows by summing \eqref{eq:second-moment-proportions} against $A_{ij}$.
\end{proof}

\begin{proposition}
\label{prop:higher-polynomial-moments}
Let $r=(r_1,\ldots,r_d)\in\mathbb N_0^d$.  Then
\begin{equation}
\label{eq:higher-raw-moments}
\mathbb E\left[
\prod_{j=1}^d (X_{n+1}^{M,j})^{r_j}
\,\middle|\,\mathcal F_n^M
\right]
=
\sum_{0\leq \alpha_j\leq r_j}
\left(\prod_{j=1}^d S(r_j,\alpha_j)\right)
(M)_{|\alpha|}
\prod_{j=1}^d p_{n,j}^{\alpha_j},
\end{equation}
where $S(a,b)$ denotes the Stirling number of the second kind, defined by
\[
x^a=\sum_{b=0}^a S(a,b)(x)_b.
\]
In particular, for fixed $r$ as $M\to\infty$,
\begin{equation}
\label{eq:higher-proportion-asymptotic}
\mathbb E\left[
\prod_{j=1}^d (x_{n+1}^{M,j})^{r_j}
\,\middle|\,\mathcal F_n^M
\right]
=
\prod_{j=1}^d p_{n,j}^{r_j}+O(M^{-1}),
\end{equation}
where the constant in $O(M^{-1})$ depends only on $r$ and $d$.
\end{proposition}

\begin{proof}
For each coordinate,
\[
(X_{n+1}^{M,j})^{r_j}
=
\sum_{\alpha_j=0}^{r_j}S(r_j,\alpha_j)(X_{n+1}^{M,j})_{\alpha_j}.
\]
Multiplying over $j=1,\ldots,d$ gives
\[
\prod_{j=1}^d (X_{n+1}^{M,j})^{r_j}
=
\sum_{0\leq\alpha_j\leq r_j}
\left(\prod_{j=1}^dS(r_j,\alpha_j)\right)
\prod_{j=1}^d(X_{n+1}^{M,j})_{\alpha_j}.
\]
Taking conditional expectations and using Proposition \ref{prop:factorial-moments} proves \eqref{eq:higher-raw-moments}.  Dividing by $M^{|r|}$ gives the corresponding formula for proportions.  The leading contribution is the term $\alpha=r$, for which
\[
\frac{(M)_{|r|}}{M^{|r|}}=1+O(M^{-1}).
\]
Every term with $|\alpha|<|r|$ is at most of order $M^{-1}$ after division by $M^{|r|}$, because $|\alpha|\leq |r|-1$.  This proves \eqref{eq:higher-proportion-asymptotic}.
\end{proof}

\begin{remark}
The preceding formulas imply the usual local second-order expansion.  Let $f$ be a $C^3$ function on an open neighbourhood of $\Delta_d$.  Then, conditionally on $\mathcal F_n^M$,
\begin{equation}
\label{eq:smooth-observable-expansion}
\mathbb E[f(x_{n+1}^M)\mid\mathcal F_n^M]
=
f(p_n)
+
\frac{1}{2M}\operatorname{tr}\left(D^2f(p_n)\Sigma(p_n)\right)
+
O(M^{-3/2}),
\end{equation}
provided the third derivatives of $f$ are bounded.  Indeed, Taylor expansion around $p_n$ gives
\[
f(x_{n+1}^M)
=
f(p_n)
+
\nabla f(p_n)\cdot (x_{n+1}^M-p_n)
+
\frac12 (x_{n+1}^M-p_n)^{\mathsf T}D^2f(p_n)(x_{n+1}^M-p_n)
+R_{n+1}^M.
\]
The first-order term has conditional expectation zero.  The expectation of the quadratic term is
\[
\frac12\operatorname{tr}\left(D^2f(p_n)\operatorname{Cov}(x_{n+1}^M\mid\mathcal F_n^M)\right)
=
\frac{1}{2M}\operatorname{tr}\left(D^2f(p_n)\Sigma(p_n)\right).
\]
The Taylor remainder is controlled by a constant times
$\mathbb E[\|x_{n+1}^M-p_n\|_2^3\mid\mathcal F_n^M]$.  To bound this term
uniformly in $p_n$, write the $j$th coordinate of $x_{n+1}^M-p_n$ as
$M^{-1}S_{M,j}$, where $S_{M,j}$ is a sum of $M$ independent centered
Bernoulli variables.  Since the summands are bounded by one in absolute value,
the fourth-moment expansion for a sum of independent centered variables gives,
uniformly in the Bernoulli parameter,
\[
  \mathbb E S_{M,j}^2\leq M,
  \qquad
  \mathbb E S_{M,j}^4\leq 3M^2.
\]
Consequently, by Cauchy--Schwarz,
\[
  \mathbb E|S_{M,j}|^3
  \leq
  \bigl(\mathbb E S_{M,j}^2\,\mathbb E S_{M,j}^4\bigr)^{1/2}
  \leq \sqrt3\,M^{3/2}.
\]
Using $\|z\|_2^3\leq\sqrt d\sum_{j=1}^d|z_j|^3$ now yields
\[
  \mathbb E[\|x_{n+1}^M-p_n\|_2^3\mid\mathcal F_n^M]
  \leq \sqrt3\,d^{3/2}M^{-3/2}.
\]
Thus the remainder in \eqref{eq:smooth-observable-expansion} is
$O(M^{-3/2})$, uniformly in $p_n\in\Delta_d$, with a constant depending only
on $d$ and the bound on the third derivatives of $f$.
\end{remark}

\begin{remark}
The martingale difference representation \eqref{eq:moment-stochastic-recursion} is the starting point for the law of large numbers and central limit theorem.  If $v_{n+1}=V(v_n)$ is the deterministic orbit and
\[
Z_n^M:=\sqrt M(x_n^M-v_n),
\]
then
\[
Z_{n+1}^M
=
\sqrt M\{V(x_n^M)-V(v_n)\}
+
\sqrt M\,U_{n+1}^M.
\]
Since $V$ is differentiable,
\[
\sqrt M\{V(x_n^M)-V(v_n)\}
=
DV(v_n)Z_n^M+o(1)
\]
along deterministic time horizons, and
\[
\mathbb E[\sqrt M\,U_{n+1}^M\mid\mathcal F_n^M]=0,
\qquad
\operatorname{Cov}(\sqrt M\,U_{n+1}^M\mid\mathcal F_n^M)=\Sigma(V(x_n^M)).
\]
The derivative of the quadratic map is
\begin{equation}
\label{eq:derivative-V-coordinate-moment}
\frac{\partial V_j}{\partial x_\ell}(x)
=
\sum_{k=1}^d c_{\ell k}^j x_k
+
\sum_{h=1}^d c_{h\ell}^j x_h.
\end{equation}
These identities lead to the Gaussian fluctuation recursion
\[
Z_{n+1}=DV(v_n)Z_n+\xi_{n+1},
\qquad
\xi_{n+1}\sim \mathcal N(0,\Sigma(V(v_n))),
\]
which is developed in the central limit theorem section.
\end{remark}

\section{Law of large numbers and concentration}
\label{sec:lln-concentration}

The conditional moment identities of the previous section show that the empirical process is a noisy version of the deterministic quadratic recursion.  The purpose of this section is to make this statement quantitative.

Throughout this section we write
\[
  x_n^M:=\frac{X_n^M}{M},
  \qquad
  \mathcal F_n^M:=\sigma(X_0^M,\ldots,X_n^M),
\]
and, for a prescribed initial point $v_0\in\Delta_d$, we define the deterministic orbit
\begin{equation}
\label{eq:deterministic-orbit}
  v_{n+1}=V(v_n),
  \qquad n\geq 0.
\end{equation}
Equivalently, $v_n=V^n(v_0)$.  We shall use the norms
\[
  \|z\|_1=\sum_{j=1}^d |z_j|,
  \qquad
  \|z\|_2=\left(\sum_{j=1}^d z_j^2\right)^{1/2},
  \qquad
  \|z\|_\infty=\max_{1\leq j\leq d}|z_j|.
\]

\subsection{Lipschitz estimates for the quadratic map}

The following elementary bounds will be used repeatedly.

\begin{lemma}
\label{lem:V-lipschitz}
For all $x,y\in\Delta_d$,
\begin{equation}
\label{eq:V-L1-Lipschitz}
  \|V(x)-V(y)\|_1\leq 2\|x-y\|_1.
\end{equation}
Moreover, $V$ is Lipschitz for the $\ell^\infty$ norm.  More precisely, one may take
\begin{equation}
\label{eq:Vinfty-Lipschitz}
  \|V(x)-V(y)\|_\infty\leq 2d\|x-y\|_\infty,
  \qquad x,y\in\Delta_d.
\end{equation}
In what follows, $L_\infty$ denotes any Lipschitz constant of $V$ with respect to $\|\cdot\|_\infty$; for example, $L_\infty=2d$ is always admissible.
\end{lemma}

\begin{proof}
For $j=1,\ldots,d$,
\[
  V_j(x)-V_j(y)
  =\sum_{h,k=1}^d c_{hk}^j(x_hx_k-y_hy_k).
\]
Using the stochasticity condition $\sum_{j=1}^d c_{hk}^j=1$, we obtain
\begin{align*}
  \|V(x)-V(y)\|_1
  &=\sum_{j=1}^d\left|\sum_{h,k=1}^d c_{hk}^j(x_hx_k-y_hy_k)\right| \\
  &\leq \sum_{h,k=1}^d\sum_{j=1}^d c_{hk}^j |x_hx_k-y_hy_k| \\
  &=\sum_{h,k=1}^d |x_hx_k-y_hy_k|.
\end{align*}
Now
\[
  x_hx_k-y_hy_k=x_h(x_k-y_k)+(x_h-y_h)y_k.
\]
Hence
\begin{align*}
  \sum_{h,k=1}^d |x_hx_k-y_hy_k|
  &\leq \sum_{h,k=1}^d x_h|x_k-y_k|
       +\sum_{h,k=1}^d |x_h-y_h|y_k \\
  &=\left(\sum_{h=1}^d x_h\right)\|x-y\|_1
    +\|x-y\|_1\left(\sum_{k=1}^d y_k\right) \\
  &=2\|x-y\|_1,
\end{align*}
which proves \eqref{eq:V-L1-Lipschitz}.

For the $\ell^\infty$ bound, again write
\[
  x_hx_k-y_hy_k=x_h(x_k-y_k)+(x_h-y_h)y_k.
\]
Since $0\leq c_{hk}^j\leq 1$, for each fixed $j$ we have
\begin{align*}
  |V_j(x)-V_j(y)|
  &\leq \sum_{h,k=1}^d c_{hk}^j x_h|x_k-y_k|
       +\sum_{h,k=1}^d c_{hk}^j |x_h-y_h|y_k \\
  &\leq \|x-y\|_\infty
       \left(\sum_{h=1}^d x_h\sum_{k=1}^d c_{hk}^j
       +\sum_{k=1}^d y_k\sum_{h=1}^d c_{hk}^j\right) \\
  &\leq \|x-y\|_\infty(d+d)
   =2d\|x-y\|_\infty.
\end{align*}
Taking the maximum over $j$ gives \eqref{eq:Vinfty-Lipschitz}.
\end{proof}

\begin{corollary}
\label{cor:iterate-lipschitz}
For every $n\geq0$ and $x,y\in\Delta_d$,
\begin{equation}
\label{eq:iterate-Lipschitz}
  \|V^n(x)-V^n(y)\|_\infty
  \leq L_\infty^n\|x-y\|_\infty.
\end{equation}
\end{corollary}

\subsection{The stochastic error decomposition}

Define the one-step sampling error by
\begin{equation}
\label{eq:eta-definition}
  \eta_{n+1}^M:=x_{n+1}^M-V(x_n^M),
  \qquad n\geq0.
\end{equation}
Then the empirical process satisfies the exact recursion
\begin{equation}
\label{eq:stochastic-recursion}
  x_{n+1}^M=V(x_n^M)+\eta_{n+1}^M.
\end{equation}
This is the central representation behind both the law of large numbers and the fluctuation theory.

\begin{lemma}
\label{lem:one-step-error}
Let
\[
  p_n^M:=V(x_n^M).
\]
Then, for every $n\geq0$,
\begin{align}
\label{eq:eta-mean-zero}
  \mathbb E[\eta_{n+1}^M\mid\mathcal F_n^M]&=0, \\
\label{eq:eta-covariance}
  \mathbb E[\eta_{n+1}^M(\eta_{n+1}^M)^{\mathsf T}\mid\mathcal F_n^M]
  &=\frac1M\Sigma(p_n^M),
\end{align}
where
\[
  \Sigma(p):=\operatorname{diag}(p)-pp^{\mathsf T},
  \qquad p\in\Delta_d.
\]
Consequently,
\begin{equation}
\label{eq:eta-L2-bound}
  \mathbb E[\|\eta_{n+1}^M\|_2^2\mid\mathcal F_n^M]
  =\frac1M\left(1-\sum_{j=1}^d (p_{n,j}^M)^2\right)
  \leq \frac1M.
\end{equation}
Moreover, for every $u>0$,
\begin{equation}
\label{eq:conditional-hoeffding}
  \mathbb P(\|\eta_{n+1}^M\|_\infty>u\mid\mathcal F_n^M)
  \leq 2d\exp(-2Mu^2)
  \qquad\text{a.s.}
\end{equation}
\end{lemma}

\begin{proof}
Conditionally on $\mathcal F_n^M$, the random vector $X_{n+1}^M$ has multinomial law with total mass $M$ and probability vector $p_n^M=V(x_n^M)$.  The conditional first moment and covariance formulas from the previous section give
\[
  \mathbb E[x_{n+1}^M\mid\mathcal F_n^M]=p_n^M,
  \qquad
  \operatorname{Cov}(x_{n+1}^M\mid\mathcal F_n^M)=\frac1M\Sigma(p_n^M).
\]
Since $\eta_{n+1}^M=x_{n+1}^M-p_n^M$, this proves \eqref{eq:eta-mean-zero} and \eqref{eq:eta-covariance}.  Taking traces in \eqref{eq:eta-covariance} gives
\[
  \mathbb E[\|\eta_{n+1}^M\|_2^2\mid\mathcal F_n^M]
  =\frac1M\operatorname{tr}\Sigma(p_n^M)
  =\frac1M\left(\sum_{j=1}^d p_{n,j}^M-\sum_{j=1}^d (p_{n,j}^M)^2\right),
\]
and \eqref{eq:eta-L2-bound} follows because $p_n^M\in\Delta_d$.

It remains to prove \eqref{eq:conditional-hoeffding}.  Conditional on $\mathcal F_n^M$, the marginal distribution of $X_{n+1,j}^M$ is binomial with parameters $M$ and $p_{n,j}^M$.  Therefore $x_{n+1,j}^M$ is the average of $M$ Bernoulli random variables with mean $p_{n,j}^M$.  Hoeffding's inequality \cite{Hoeffding1963} gives
\[
  \mathbb P(|x_{n+1,j}^M-p_{n,j}^M|>u\mid\mathcal F_n^M)
  \leq 2\exp(-2Mu^2).
\]
Although the coordinates of a multinomial vector are not independent, the union bound gives
\[
  \mathbb P(\|x_{n+1}^M-p_n^M\|_\infty>u\mid\mathcal F_n^M)
  \leq \sum_{j=1}^d
  \mathbb P(|x_{n+1,j}^M-p_{n,j}^M|>u\mid\mathcal F_n^M),
\]
which proves \eqref{eq:conditional-hoeffding}.
\end{proof}

\subsection{A deterministic error recursion}

The next lemma separates the deterministic amplification of previous errors from the new sampling error at each step.

\begin{lemma}
\label{lem:discrete-gronwall}
Let
\[
  E_n^M:=\|x_n^M-v_n\|_\infty,
  \qquad
  R_{n+1}^M:=\|\eta_{n+1}^M\|_\infty.
\]
Then, for every $n\geq0$,
\begin{equation}
\label{eq:error-recursion}
  E_{n+1}^M\leq L_\infty E_n^M+R_{n+1}^M.
\end{equation}
Consequently,
\begin{equation}
\label{eq:iterated-error}
  E_n^M
  \leq L_\infty^n E_0^M
  +\sum_{s=1}^n L_\infty^{n-s}R_s^M,
  \qquad n\geq1.
\end{equation}
For $T\geq1$, set
\begin{equation}
\label{eq:AT-BT-definitions}
  A_T:=\sum_{r=0}^{T-1}L_\infty^r,
  \qquad
  B_T:=\max_{0\leq r\leq T}L_\infty^r.
\end{equation}
Equivalently, if $L_\infty\neq 1$, then $A_T=(L_\infty^T-1)/(L_\infty-1)$, while $A_T=T$ if $L_\infty=1$.  Then
\begin{equation}
\label{eq:max-error-bound}
  \max_{0\leq n\leq T}E_n^M
  \leq B_T E_0^M+A_T\max_{1\leq s\leq T}R_s^M.
\end{equation}
\end{lemma}

\begin{proof}
Using \eqref{eq:stochastic-recursion} and \eqref{eq:deterministic-orbit},
\[
  x_{n+1}^M-v_{n+1}
  =V(x_n^M)-V(v_n)+\eta_{n+1}^M.
\]
Taking the $\ell^\infty$ norm and applying the Lipschitz bound for $V$ gives
\[
  E_{n+1}^M
  \leq L_\infty E_n^M+R_{n+1}^M,
\]
which is \eqref{eq:error-recursion}.  Iterating this inequality yields \eqref{eq:iterated-error}.  Finally, for $0\leq n\leq T$,
\[
  L_\infty^nE_0^M\leq B_TE_0^M
\]
and
\[
  \sum_{s=1}^n L_\infty^{n-s}R_s^M
  \leq \left(\sum_{r=0}^{T-1}L_\infty^r\right)
      \max_{1\leq s\leq T}R_s^M
  =A_T\max_{1\leq s\leq T}R_s^M.
\]
Taking the maximum over $n\leq T$ proves \eqref{eq:max-error-bound}.
\end{proof}

\subsection{Finite-time concentration}

We now combine the previous two lemmas.  The result is a finite-horizon concentration inequality around the deterministic orbit.  The estimate is explicit in the population size $M$ and in the deterministic Lipschitz amplification constants $A_T$ and $B_T$.

\begin{theorem}
\label{thm:concentration}
Fix $T\geq1$ and $\varepsilon>0$.  Let $A_T$ and $B_T$ be defined by \eqref{eq:AT-BT-definitions}.  For every $\delta\geq0$ such that $B_T\delta<\varepsilon$,
\begin{equation}
\label{eq:concentration-random-initial}
  \mathbb P\left(
  \max_{0\leq n\leq T}\|x_n^M-v_n\|_\infty>\varepsilon
  \right)
  \leq
  \mathbb P(\|x_0^M-v_0\|_\infty>\delta)
  +2dT\exp\left
  (-2M\left(\frac{\varepsilon-B_T\delta}{A_T}\right)^2\right).
\end{equation}
In particular, if $x_0^M$ is deterministic and
\[
  \delta_M:=\|x_0^M-v_0\|_\infty
  \qquad\text{satisfies}\qquad
  B_T\delta_M<\varepsilon,
\]
then
\begin{equation}
\label{eq:concentration-deterministic-initial}
  \mathbb P\left(
  \max_{0\leq n\leq T}\|x_n^M-v_n\|_\infty>\varepsilon
  \right)
  \leq
  2dT\exp\left
  (-2M\left(\frac{\varepsilon-B_T\delta_M}{A_T}\right)^2\right).
\end{equation}
If, moreover, $x_0^M=v_0$ (for a population size $M$ such that
$v_0\in\Delta_d^M$), then
\begin{equation}
\label{eq:concentration-exact-initial}
  \mathbb P\left(
  \max_{0\leq n\leq T}\|x_n^M-v_n\|_\infty>\varepsilon
  \right)
  \leq
  2dT\exp\left(-\frac{2M\varepsilon^2}{A_T^2}\right).
\end{equation}
\end{theorem}

\begin{proof}
Let
\[
  a:=\frac{\varepsilon-B_T\delta}{A_T}>0.
\]
By the deterministic estimate \eqref{eq:max-error-bound}, on the event
\[
  \{E_0^M\leq\delta\}\cap\left\{\max_{1\leq s\leq T}R_s^M\leq a\right\},
\]
we have
\[
  \max_{0\leq n\leq T}E_n^M
  \leq B_T\delta+A_Ta
  =\varepsilon.
\]
Therefore
\[
  \left\{\max_{0\leq n\leq T}E_n^M>\varepsilon\right\}
  \subseteq
  \{E_0^M>\delta\}
  \cup
  \left\{\max_{1\leq s\leq T}R_s^M>a\right\}.
\]
Taking probabilities gives
\[
  \mathbb P\left(\max_{0\leq n\leq T}E_n^M>\varepsilon\right)
  \leq
  \mathbb P(E_0^M>\delta)
  +\mathbb P\left(\max_{1\leq s\leq T}R_s^M>a\right).
\]
For the second term, use the union bound and the conditional Hoeffding estimate \eqref{eq:conditional-hoeffding}:
\begin{align*}
  \mathbb P\left(\max_{1\leq s\leq T}R_s^M>a\right)
  &\leq \sum_{s=1}^T \mathbb P(R_s^M>a) \\
  &=\sum_{s=1}^T
    \mathbb E\left[\mathbb P(R_s^M>a\mid\mathcal F_{s-1}^M)\right] \\
  &\leq 2dT\exp(-2Ma^2).
\end{align*}
Substituting the value of $a$ proves \eqref{eq:concentration-random-initial}.  The deterministic-initial estimates \eqref{eq:concentration-deterministic-initial} and \eqref{eq:concentration-exact-initial} are immediate special cases.
\end{proof}

\begin{corollary}
\label{cor:exponential-rate}
Fix $T\geq1$ and $\varepsilon>0$, and consider a sequence of population sizes
for which $v_0\in\Delta_d^M$ and $x_0^M=v_0$.  Then
\begin{equation}
\label{eq:finite-horizon-exponential-rate}
  \limsup_{M\to\infty}\frac1M
  \log \mathbb P\left(
  \max_{0\leq n\leq T}\|x_n^M-v_n\|_\infty>\varepsilon
  \right)
  \leq -\frac{2\varepsilon^2}{A_T^2}.
\end{equation}
\end{corollary}

\begin{proof}
Take logarithms in \eqref{eq:concentration-exact-initial}, divide by $M$, and let $M\to\infty$.  The term $M^{-1}\log(2dT)$ vanishes.
\end{proof}

\subsection{Finite-horizon law of large numbers}

\begin{theorem}
\label{thm:lln}
Fix $T\geq1$.  Suppose
\begin{equation}
\label{eq:initial-convergence-in-probability}
  x_0^M\longrightarrow v_0
  \qquad\text{in probability as }M\to\infty.
\end{equation}
Then
\begin{equation}
\label{eq:lln-infinity}
  \max_{0\leq n\leq T}\|x_n^M-v_n\|_\infty
  \longrightarrow 0
  \qquad\text{in probability as }M\to\infty.
\end{equation}
Consequently, since all norms on $\mathbb R^d$ are equivalent,
\begin{equation}
\label{eq:lln-any-norm}
  \max_{0\leq n\leq T}\|x_n^M-v_n\|
  \longrightarrow 0
  \qquad\text{in probability}
\end{equation}
for any norm $\|\cdot\|$ on $\mathbb R^d$.
\end{theorem}

\begin{proof}
Fix $\varepsilon>0$.  Since $B_T\geq1$, choose
\[
  \delta:=\frac{\varepsilon}{2B_T}.
\]
Then $B_T\delta=\varepsilon/2<\varepsilon$.  Applying Theorem \ref{thm:concentration}, we obtain
\[
  \mathbb P\left(
  \max_{0\leq n\leq T}\|x_n^M-v_n\|_\infty>\varepsilon
  \right)
  \leq
  \mathbb P\left(\|x_0^M-v_0\|_\infty>\frac{\varepsilon}{2B_T}\right)
  +2dT\exp\left(-\frac{M\varepsilon^2}{2A_T^2}\right).
\]
The first term converges to zero by \eqref{eq:initial-convergence-in-probability}; the second term converges to zero exponentially fast.  This proves \eqref{eq:lln-infinity}.  The assertion for an arbitrary norm follows by norm equivalence in finite dimension.
\end{proof}

\begin{proposition}
\label{prop:regularity-two-scale}
Assume that \(V\) is regular, and define
\[
\Pi(x):=\lim_{n\to\infty}V^n(x),
        \qquad x\in\Delta_d .
\]
If \(x_0^M\to x\) in probability, then for every \(\varepsilon>0\),
\[
\lim_{n\to\infty}\limsup_{M\to\infty}
\mathbb P\left(
\|x_n^M-\Pi(x)\|>\varepsilon
\right)
=0 .
\]
\end{proposition}

\begin{proof}
For \(n=0\), the assertion \(x_0^M\to V^0(x)=x\) is exactly the hypothesis.
Let \(n\geq1\) be fixed.  Apply Theorem~\ref{thm:lln} with horizon \(T=n\)
and deterministic initial point \(v_0=x\).  Since the deterministic orbit is
defined by \(v_{r+1}=V(v_r)\), we have \(v_r=V^r(x)\).  Therefore
\[
  \max_{0\leq r\leq n}\|x_r^M-V^r(x)\|
  \longrightarrow 0
  \qquad\text{in probability as }M\to\infty .
\]
In particular,
\[
  x_n^M\longrightarrow V^n(x)
  \qquad\text{in probability as }M\to\infty .
\]

Now let \(\varepsilon>0\).  By regularity,
\[
  V^n(x)\longrightarrow \Pi(x).
\]
Hence there exists \(n_\varepsilon\geq0\) such that
\[
  \|V^n(x)-\Pi(x)\|\leq \frac{\varepsilon}{2}
  \qquad\text{for all }n\geq n_\varepsilon .
\]
For each fixed \(n\geq n_\varepsilon\), the triangle inequality gives
\[
  \left\{\|x_n^M-\Pi(x)\|>\varepsilon\right\}
  \subseteq
  \left\{\|x_n^M-V^n(x)\|>\frac{\varepsilon}{2}\right\}.
\]
Therefore,
\[
\limsup_{M\to\infty}
\mathbb P\left(\|x_n^M-\Pi(x)\|>\varepsilon\right)
\leq
\limsup_{M\to\infty}
\mathbb P\left(\|x_n^M-V^n(x)\|>\frac{\varepsilon}{2}\right)
=0 .
\]
Thus the inner \(\limsup\) is zero for every \(n\geq n_\varepsilon\), and
consequently
\[
\lim_{n\to\infty}\limsup_{M\to\infty}
\mathbb P\left(\|x_n^M-\Pi(x)\|>\varepsilon\right)
=0 .
\]
\end{proof}

\subsection{A mean-square version}

The previous theorem gives a high-probability estimate.  We also record a useful $L^2$ estimate, because it is often the most convenient form for proving weak convergence of functionals.

\begin{proposition}
\label{prop:mean-square-estimate}
Let $L_2$ be a Lipschitz constant of $V$ with respect to the Euclidean norm.  For example, one may take $L_2=2\sqrt d$.  Then, for every $n\geq0$,
\begin{equation}
\label{eq:mean-square-estimate}
  \mathbb E\|x_n^M-v_n\|_2^2
  \leq
  L_2^{2n}\mathbb E\|x_0^M-v_0\|_2^2
  +\frac1M\sum_{r=0}^{n-1}L_2^{2r}.
\end{equation}
In particular, if $\mathbb E\|x_0^M-v_0\|_2^2\to0$, then for every fixed $T\geq1$,
\begin{equation}
\label{eq:L2-LLN}
  \max_{0\leq n\leq T}\mathbb E\|x_n^M-v_n\|_2^2
  \longrightarrow0.
\end{equation}
\end{proposition}

\begin{proof}
The bound $L_2=2\sqrt d$ follows from Lemma \ref{lem:V-lipschitz}, since
\[
  \|V(x)-V(y)\|_2
  \leq \|V(x)-V(y)\|_1
  \leq 2\|x-y\|_1
  \leq 2\sqrt d\|x-y\|_2.
\]
Let
\[
  D_n^M:=x_n^M-v_n.
\]
Using \eqref{eq:stochastic-recursion} and \eqref{eq:deterministic-orbit},
\[
  D_{n+1}^M=V(x_n^M)-V(v_n)+\eta_{n+1}^M.
\]
Condition on $\mathcal F_n^M$.  The vector $V(x_n^M)-V(v_n)$ is $\mathcal F_n^M$-measurable and, by \eqref{eq:eta-mean-zero},
\[
  \mathbb E[\eta_{n+1}^M\mid\mathcal F_n^M]=0.
\]
Therefore the cross term vanishes:
\begin{align*}
  \mathbb E[\|D_{n+1}^M\|_2^2\mid\mathcal F_n^M]
  &=\|V(x_n^M)-V(v_n)\|_2^2
    +\mathbb E[\|\eta_{n+1}^M\|_2^2\mid\mathcal F_n^M] \\
  &\leq L_2^2\|D_n^M\|_2^2+\frac1M,
\end{align*}
where the last step uses the Lipschitz property and \eqref{eq:eta-L2-bound}.  Taking expectations yields
\[
  \mathbb E\|D_{n+1}^M\|_2^2
  \leq L_2^2\mathbb E\|D_n^M\|_2^2+\frac1M.
\]
Iterating this scalar recursion gives \eqref{eq:mean-square-estimate}.  The convergence in \eqref{eq:L2-LLN} follows immediately for fixed $T$.
\end{proof}

\begin{remark}
The constants $A_T$ and $B_T$ may grow with $T$ when $L_\infty>1$.  Thus the preceding estimates are finite-horizon estimates.  Uniform-in-time laws of large numbers require additional dynamical assumptions on $V$, such as contraction, global stability of an attracting fixed point, or a suitable Lyapunov condition.  For example, if $L_\infty<1$, then $B_T=1$ and $A_T\leq(1-L_\infty)^{-1}$ uniformly in $T$.
\end{remark}

\section{Central limit theorem}
\label{sec:central-limit-theorem}

The law of large numbers identifies the deterministic orbit
\[
  v_{n+1}=V(v_n),
  \qquad n\geq 0,
\]
as the first-order approximation to the empirical process.  We now identify the fluctuations around this orbit.  The natural fluctuation scale is $M^{-1/2}$, as suggested by the conditional covariance formula
\[
  \Cov(x_{n+1}^M\mid\mathcal F_n^M)
  =\frac1M\Sigma(V(x_n^M)),
  \qquad
  \Sigma(p):=\diag(p)-pp^{\mathsf T}.
\]
Define
\[
  Z_n^M:=\sqrt M\,(x_n^M-v_n),
  \qquad
  \eta_{n+1}^M:=x_{n+1}^M-V(x_n^M),
  \qquad
  \zeta_{n+1}^M:=\sqrt M\,\eta_{n+1}^M .
\]
Then
\begin{equation}
\label{eq:clt-basic-recursion}
  Z_{n+1}^M
  =\sqrt M\{V(x_n^M)-V(v_n)\}+\zeta_{n+1}^M .
\end{equation}
The first term will be linearized by the derivative of $V$, while the second term converges to a Gaussian multinomial fluctuation.

Let
\[
  H:=T\Delta_d:=\left\{u\in\R^d:\sum_{j=1}^d u_j=0\right\}
\]
be the tangent space of the simplex.  Since both $x_n^M$ and $v_n$ belong to $\Delta_d$, every $Z_n^M$ belongs to $H$.  The limiting fluctuations will also live in $H$.

\subsection{Linearization of the quadratic map}

For $u,w\in\R^d$, introduce the bilinear map $B:\R^d\times\R^d\to\R^d$ by
\begin{equation}
\label{eq:clt-bilinear-map}
  B_j(u,w):=\sum_{h,k=1}^d c_{hk}^j u_h w_k,
  \qquad j=1,\ldots,d.
\end{equation}
Then $V(x)=B(x,x)$.  Hence, for $y,u\in\R^d$,
\begin{align}
\label{eq:quadratic-expansion}
  V(y+u)-V(y)
  &=B(y+u,y+u)-B(y,y) \notag\\
  &=B(u,y)+B(y,u)+B(u,u).
\end{align}
Therefore the derivative of $V$ at $y$ is the linear map $DV(y)$ given by
\begin{equation}
\label{eq:derivative-V}
  [DV(y)u]_j
  =\sum_{h,k=1}^d c_{hk}^j(u_hy_k+y_hu_k),
  \qquad j=1,\ldots,d .
\end{equation}
Equivalently, its matrix entries are
\begin{equation}
\label{eq:derivative-V-entries}
  \frac{\partial V_j}{\partial x_\ell}(y)
  =\sum_{k=1}^d c_{\ell k}^j y_k+
    \sum_{h=1}^d c_{h\ell}^j y_h,
  \qquad 1\leq j,\ell\leq d.
\end{equation}
If the tensor is symmetric in the two input indices, $c_{hk}^j=c_{kh}^j$, then
\[
  \frac{\partial V_j}{\partial x_\ell}(y)
  =2\sum_{k=1}^d c_{\ell k}^j y_k .
\]

\begin{lemma}
\label{lem:derivative-preserves-tangent}
For every $y\in\Delta_d$, the linear map $DV(y)$ maps $H$ into $H$.
\end{lemma}

\begin{proof}
Let $u\in H$.  Using $\sum_{j=1}^d c_{hk}^j=1$, we obtain
\begin{align*}
  \sum_{j=1}^d [DV(y)u]_j
  &=\sum_{j=1}^d\sum_{h,k=1}^d c_{hk}^j(u_hy_k+y_hu_k) \\
  &=\sum_{h,k=1}^d (u_hy_k+y_hu_k)\sum_{j=1}^d c_{hk}^j \\
  &=\sum_{h,k=1}^d (u_hy_k+y_hu_k) \\
  &=2\left(\sum_{h=1}^d u_h\right)\left(\sum_{k=1}^d y_k\right)=0.
\end{align*}
Thus $DV(y)u\in H$.
\end{proof}

The following exact Taylor formula is the deterministic part of the fluctuation analysis.

\begin{lemma}
\label{lem:exact-quadratic-taylor}
For $x,y\in\Delta_d$,
\begin{equation}
\label{eq:exact-taylor-V}
  V(x)-V(y)=DV(y)(x-y)+B(x-y,x-y).
\end{equation}
Moreover,
\begin{equation}
\label{eq:quadratic-remainder-bound}
  \|B(u,u)\|_\infty\leq \|u\|_1^2,
  \qquad
  \|B(u,u)\|_2\leq \sqrt d\,\|u\|_1^2
  \leq d^{3/2}\|u\|_2^2 .
\end{equation}
Consequently, if $(W_M)$ is tight in $\R^d$, then
\begin{equation}
\label{eq:quadratic-remainder-vanishes}
  \frac1{\sqrt M}B(W_M,W_M)\xrightarrow[M\to\infty]{\Pbb}0.
\end{equation}
\end{lemma}

\begin{proof}
Identity \eqref{eq:exact-taylor-V} follows immediately from \eqref{eq:quadratic-expansion}.  Since $0\leq c_{hk}^j\leq 1$,
\[
  |B_j(u,u)|
  \leq \sum_{h,k=1}^d |u_h||u_k|
  =\|u\|_1^2,
\]
which gives the first bound in \eqref{eq:quadratic-remainder-bound}; the Euclidean bound follows by summing over $j$ and using $\|u\|_1\leq\sqrt d\|u\|_2$.

If $(W_M)$ is tight, then for every $R>0$,
\[
  \Pbb\left(\frac{\|B(W_M,W_M)\|_2}{\sqrt M}>\varepsilon\right)
  \leq
  \Pbb(\|W_M\|_2>R)
  +\one_{\{d^{3/2}R^2/\sqrt M>\varepsilon\}}.
\]
First choose $R$ so that the first term is small uniformly in $M$, and then let $M\to\infty$.
\end{proof}

Combining \eqref{eq:clt-basic-recursion} and \eqref{eq:exact-taylor-V}, with $x=x_n^M$ and $y=v_n$, gives
\begin{equation}
\label{eq:clt-recursion-with-remainder}
  Z_{n+1}^M
  =A_n Z_n^M+\zeta_{n+1}^M+\rho_{n+1}^M,
  \qquad
  A_n:=DV(v_n),
\end{equation}
where
\begin{equation}
\label{eq:clt-remainder}
  \rho_{n+1}^M
  :=\frac1{\sqrt M}B(Z_n^M,Z_n^M).
\end{equation}
Thus the only non-linear contribution to the fluctuation recursion is a remainder of order
\[
  M^{-1/2}\|Z_n^M\|^2 .
\]

\subsection{Gaussian limit of one-step multinomial noise}

We next prove the conditional central limit estimate for the noise term $\zeta_{n+1}^M$.

\begin{lemma}
\label{lem:uniform-multinomial-cf}
Let $Y^M(p)$ have the multinomial distribution with total mass $M$ and probability vector $p\in\Delta_d$.  Define
\[
  W^M(p):=\frac{Y^M(p)-Mp}{\sqrt M}.
\]
Then, for every $\theta\in\R^d$,
\begin{equation}
\label{eq:uniform-cf-expansion}
  \sup_{p\in\Delta_d}
  \left|
  \E\exp\{\mathrm i\theta^{\mathsf T}W^M(p)\}
  -
  \exp\left\{-\frac12\theta^{\mathsf T}\Sigma(p)\theta\right\}
  \right|
  \longrightarrow 0 .
\end{equation}
\end{lemma}

\begin{proof}
For fixed $p\in\Delta_d$, the characteristic function of $W^M(p)$ is
\begin{equation}
\label{eq:multinomial-cf}
  \phi_M(\theta,p)
  =\exp\{-\mathrm i\sqrt M\,\theta^{\mathsf T}p\}
   \left(\sum_{j=1}^d p_j\exp\{\mathrm i\theta_j/\sqrt M\}\right)^M .
\end{equation}
Put
\[
  \mu_p:=\sum_{j=1}^d p_j\theta_j,
  \qquad
  q_p:=\sum_{j=1}^d p_j\theta_j^2.
\]
Since $\theta$ is fixed and $p\in\Delta_d$, Taylor's formula gives, uniformly in $p$,
\begin{equation}
\label{eq:cf-first-expansion}
  \sum_{j=1}^d p_j\exp\{\mathrm i\theta_j/\sqrt M\}
  =1+\frac{\mathrm i\mu_p}{\sqrt M}-\frac{q_p}{2M}+O(M^{-3/2}).
\end{equation}
Let
\[
  u_M(p):=\frac{\mathrm i\mu_p}{\sqrt M}-\frac{q_p}{2M}+O(M^{-3/2}).
\]
For all sufficiently large $M$, uniformly in $p$, $|u_M(p)|\leq 1/2$.  Therefore
\[
  \log(1+u_M(p))
  =u_M(p)-\frac12u_M(p)^2+O(|u_M(p)|^3),
\]
again uniformly in $p$.  Since
\[
  u_M(p)^2=-\frac{\mu_p^2}{M}+O(M^{-3/2}),
\]
we obtain
\begin{equation}
\label{eq:log-cf-expansion}
  M\log(1+u_M(p))
  =\mathrm i\sqrt M\,\mu_p-\frac12(q_p-\mu_p^2)+O(M^{-1/2}),
\end{equation}
uniformly in $p$.  Substituting this into \eqref{eq:multinomial-cf} yields
\[
  \log\phi_M(\theta,p)
  =-\frac12(q_p-\mu_p^2)+O(M^{-1/2}).
\]
Finally,
\[
  q_p-\mu_p^2
  =\sum_{j=1}^d p_j\theta_j^2-
    \left(\sum_{j=1}^d p_j\theta_j\right)^2
  =\theta^{\mathsf T}\Sigma(p)\theta .
\]
Exponentiating the preceding estimate proves \eqref{eq:uniform-cf-expansion}.
\end{proof}

\begin{lemma}
\label{lem:asymptotic-independence}
Let $\mathcal G_M$ be sigma-fields, let $W_M$ be $\mathcal G_M$-measurable random vectors, and let $Y_M$ be random vectors.  Assume that $W_M\Rightarrow W$ and that, for every $\theta\in\R^d$,
\begin{equation}
\label{eq:conditional-cf-convergence-general}
  \E[\exp\{\mathrm i\theta^{\mathsf T}Y_M\}\mid\mathcal G_M]
  \xrightarrow[M\to\infty]{\Pbb}
  \psi(\theta),
\end{equation}
where $\psi$ is the characteristic function of a random vector $Y$.  Then
\[
  (W_M,Y_M)\Rightarrow (W,Y^*),
\]
where $Y^*$ has the same law as $Y$ and is independent of $W$.
\end{lemma}

\begin{proof}
For arbitrary test vectors $s$ and $\theta$,
\begin{align*}
  \E\exp\{\mathrm i s^{\mathsf T}W_M+
            \mathrm i\theta^{\mathsf T}Y_M\}
  &=\E\left[
      \exp\{\mathrm i s^{\mathsf T}W_M\}
      \E[\exp\{\mathrm i\theta^{\mathsf T}Y_M\}\mid\mathcal G_M]
    \right].
\end{align*}
By \eqref{eq:conditional-cf-convergence-general}, boundedness of characteristic functions, and dominated convergence in probability,
\[
  \E\left[
      \exp\{\mathrm i s^{\mathsf T}W_M\}
      \left(
      \E[\exp\{\mathrm i\theta^{\mathsf T}Y_M\}\mid\mathcal G_M]-\psi(\theta)
      \right)
    \right]\to 0.
\]
Since $W_M\Rightarrow W$,
\[
  \E\exp\{\mathrm i s^{\mathsf T}W_M\}\to
  \E\exp\{\mathrm i s^{\mathsf T}W\}.
\]
Thus the joint characteristic functions converge to
\[
  \E\exp\{\mathrm i s^{\mathsf T}W\}\,\psi(\theta),
\]
which is the characteristic function of $(W,Y^*)$ with $Y^*$ independent of $W$.  This proves the claim.
\end{proof}

For our process, conditionally on $\mathcal F_n^M$,
\[
  X_{n+1}^M\sim \operatorname{Multinomial}(M,p_n^M),
  \qquad
  p_n^M:=V(x_n^M).
\]
Hence
\[
  \zeta_{n+1}^M
  =\frac{X_{n+1}^M-Mp_n^M}{\sqrt M}.
\]
The preceding uniform expansion gives, for every $\theta\in\R^d$,
\begin{equation}
\label{eq:conditional-cf-zeta}
  \E[\exp\{\mathrm i\theta^{\mathsf T}\zeta_{n+1}^M\}\mid\mathcal F_n^M]
  -
  \exp\left\{-\frac12\theta^{\mathsf T}\Sigma(p_n^M)\theta\right\}
  \xrightarrow[M\to\infty]{\Pbb}0.
\end{equation}
If $x_n^M\to v_n$ in probability, then $p_n^M=V(x_n^M)\to V(v_n)=v_{n+1}$ in probability, and therefore
\begin{equation}
\label{eq:conditional-cf-zeta-limit}
  \E[\exp\{\mathrm i\theta^{\mathsf T}\zeta_{n+1}^M\}\mid\mathcal F_n^M]
  \xrightarrow[M\to\infty]{\Pbb}
  \exp\left\{-\frac12\theta^{\mathsf T}\Sigma(v_{n+1})\theta\right\}.
\end{equation}
The matrix $\Sigma(v_{n+1})$ is nonnegative definite and satisfies $\Sigma(v_{n+1})\one=0$, so this is the characteristic function of a possibly degenerate centered Gaussian random vector supported on $H$.

\subsection{Finite-horizon central limit theorem}

\begin{theorem}
\label{thm:clt}
Fix $T\geq 1$.  Suppose that
\begin{equation}
\label{eq:initial-clt-assumption}
  Z_0^M:=\sqrt M(x_0^M-v_0)\Rightarrow Z_0
\end{equation}
in $H$.  Let
\[
  A_n:=DV(v_n)|_H,
  \qquad n=0,\ldots,T-1.
\]
Let $\xi_1,\ldots,\xi_T$ be independent random vectors, independent of $Z_0$, such that
\begin{equation}
\label{eq:xi-law}
  \xi_{n+1}\sim \mathcal N_H(0,\Sigma(v_{n+1})),
  \qquad n=0,
  \ldots,T-1.
\end{equation}
Here $\mathcal N_H(0,\Sigma(v_{n+1}))$ denotes the centered Gaussian law on $H$ with covariance matrix $\Sigma(v_{n+1})$.  Define recursively
\begin{equation}
\label{eq:gaussian-recursion}
  Z_{n+1}=A_n Z_n+\xi_{n+1},
  \qquad n=0,\ldots,T-1.
\end{equation}
Then
\begin{equation}
\label{eq:path-clt}
  (Z_0^M,Z_1^M,\ldots,Z_T^M)
  \Rightarrow
  (Z_0,Z_1,
  \ldots,Z_T)
\end{equation}
in $H^{T+1}$.
\end{theorem}

\begin{proof}
We prove the result by induction on the time horizon.  The case $n=0$ is precisely the assumption \eqref{eq:initial-clt-assumption}.

Assume that, for some $n<T$,
\[
  (Z_0^M,
  \ldots,Z_n^M)
  \Rightarrow
  (Z_0,
  \ldots,Z_n).
\]
In particular, $Z_n^M$ is tight, and therefore
\[
  x_n^M-v_n=\frac{Z_n^M}{\sqrt M}
  \xrightarrow[M\to\infty]{\Pbb}0.
\]
By continuity of $V$,
\[
  p_n^M:=V(x_n^M)\xrightarrow[M\to\infty]{\Pbb}V(v_n)=v_{n+1}.
\]
Consequently, \eqref{eq:conditional-cf-zeta-limit} holds.  Apply Lemma \ref{lem:asymptotic-independence} with
\[
  \mathcal G_M=\mathcal F_n^M,
  \qquad
  W_M=(Z_0^M,
  \ldots,Z_n^M),
  \qquad
  Y_M=\zeta_{n+1}^M.
\]
We obtain
\begin{equation}
\label{eq:joint-past-noise-convergence}
  (Z_0^M,
  \ldots,Z_n^M,\zeta_{n+1}^M)
  \Rightarrow
  (Z_0,
  \ldots,Z_n,\xi_{n+1}),
\end{equation}
where $\xi_{n+1}$ is independent of $(Z_0,
\ldots,Z_n)$ and has covariance $\Sigma(v_{n+1})$.

The exact fluctuation recursion \eqref{eq:clt-recursion-with-remainder} gives
\[
  Z_{n+1}^M=A_n Z_n^M+\zeta_{n+1}^M+\rho_{n+1}^M,
  \qquad
  \rho_{n+1}^M=\frac1{\sqrt M}B(Z_n^M,Z_n^M).
\]
Since $Z_n^M$ is tight, Lemma \ref{lem:exact-quadratic-taylor} implies
\[
  \rho_{n+1}^M\xrightarrow[M\to\infty]{\Pbb}0.
\]
Combining this with \eqref{eq:joint-past-noise-convergence} and Slutsky's theorem yields
\[
  (Z_0^M,\ldots,Z_n^M,Z_{n+1}^M)
  \Rightarrow
  (Z_0,\ldots,Z_n,A_nZ_n+\xi_{n+1}).
\]
This is exactly the desired induction step.  Repeating the argument up to time $T$ proves \eqref{eq:path-clt}.
\end{proof}

\begin{remark}
The theorem does not require the deterministic orbit to stay in the interior of the simplex.  If some coordinate of $v_{n+1}$ is zero, then the corresponding multinomial variance is zero at the limit.  The covariance matrix $\Sigma(v_{n+1})$ is then more degenerate, but the characteristic-function proof above remains valid because Lemma \ref{lem:uniform-multinomial-cf} is uniform over the closed simplex $\Delta_d$.
\end{remark}

\begin{remark}
If the initial limit $Z_0$ is deterministic or Gaussian, then the whole limiting process $(Z_0,
\ldots,Z_T)$ is Gaussian.  For a general initial weak limit $Z_0$, the theorem gives a linear process with Gaussian innovations; it is conditionally Gaussian given $Z_0$, but it need not be marginally Gaussian unless $Z_0$ is Gaussian.
\end{remark}

\subsection{Mean and covariance recursions}

The preceding theorem gives an explicit recursion for the limiting covariance structure.  This is useful both for the finite-time normal approximation and for the stationary Gaussian approximation near a stable fixed point.

\begin{proposition}
\label{prop:clt-covariance-recursion}
Assume the hypotheses of Theorem \ref{thm:clt}, and assume that $Z_0$ has finite second moments.  Let
\[
  m_n:=\E Z_n,
  \qquad
  \Gamma_n:=\Cov(Z_n).
\]
Then
\begin{equation}
\label{eq:mean-recursion-clt}
  m_{n+1}=A_nm_n,
\end{equation}
and
\begin{equation}
\label{eq:covariance-recursion-clt}
  \Gamma_{n+1}=A_n\Gamma_n A_n^{\mathsf T}+\Sigma(v_{n+1}),
  \qquad n\geq 0.
\end{equation}
In particular, if $Z_0$ is centered, then all $Z_n$ are centered.
\end{proposition}

\begin{proof}
Taking expectations in
\[
  Z_{n+1}=A_nZ_n+\xi_{n+1}
\]
and using $\E\xi_{n+1}=0$ gives \eqref{eq:mean-recursion-clt}.  Since $\xi_{n+1}$ is independent of $Z_n$ and has covariance $\Sigma(v_{n+1})$,
\begin{align*}
  \Gamma_{n+1}
  &=\Cov(A_nZ_n+\xi_{n+1}) \\
  &=A_n\Gamma_n A_n^{\mathsf T}+\Cov(\xi_{n+1}) \\
  &=A_n\Gamma_n A_n^{\mathsf T}+\Sigma(v_{n+1}).
\end{align*}
This proves the claim.
\end{proof}

The covariance recursion can also be written explicitly.  For $0\leq k\leq n$, define
\[
  \Phi_{n,k}:=
  \begin{cases}
  A_{n-1}A_{n-2}\cdots A_k, & k<n,\\
  I, & k=n.
  \end{cases}
\]
Then repeated substitution in \eqref{eq:gaussian-recursion} gives
\begin{equation}
\label{eq:explicit-clt-solution}
  Z_n=\Phi_{n,0}Z_0+
  \sum_{r=0}^{n-1}\Phi_{n,r+1}\xi_{r+1}.
\end{equation}
Consequently, if $Z_0$ has covariance $\Gamma_0$, then
\begin{equation}
\label{eq:explicit-covariance-clt}
  \Gamma_n
  =\Phi_{n,0}\Gamma_0\Phi_{n,0}^{\mathsf T}
  +\sum_{r=0}^{n-1}
    \Phi_{n,r+1}\Sigma(v_{r+1})\Phi_{n,r+1}^{\mathsf T}.
\end{equation}

\begin{corollary}
\label{cor:clt-deterministic-initial}
Assume that
\[
  \sqrt M(x_0^M-v_0)\to z_0\in H
\]
in probability.  Then, for every fixed $T\geq1$,
\[
  (Z_0^M,\ldots,Z_T^M)
  \Rightarrow
  (Z_0,\ldots,Z_T),
\]
where the limit is Gaussian, $Z_0=z_0$, and
\[
  Z_{n+1}=A_nZ_n+\xi_{n+1},
  \qquad
  \xi_{n+1}\sim \mathcal N_H(0,\Sigma(v_{n+1})).
\]
The limiting mean and covariance are determined by
\[
  m_0=z_0,
  \qquad
  \Gamma_0=0,
\]
and the recursions
\[
  m_{n+1}=A_nm_n,
  \qquad
  \Gamma_{n+1}=A_n\Gamma_nA_n^{\mathsf T}+\Sigma(v_{n+1}).
\]
In particular, if $z_0=0$, then the limiting fluctuations are centered.
\end{corollary}

\subsection{Interpretation}

The fluctuation theorem says that, for fixed time horizons,
\[
  \sqrt M\,(x_n^M-v_n)\Rightarrow Z_n.
\]
The linear term $A_nZ_n$ propagates the existing error through the derivative of the deterministic quadratic map, while the independent Gaussian increment $\xi_{n+1}$ represents the new sampling noise introduced by the multinomial transition at time $n+1$.  Thus the deterministic quadratic dynamics control the drift of the empirical process, and the matrices
\[
  \Sigma(v_{n+1})=\diag(v_{n+1})-v_{n+1}v_{n+1}^{\mathsf T}
\]
control the covariance of the finite-population noise.

\section{Invariant laws and stable equilibria}
\label{sec:invariant-laws}

We now study invariant probability measures of the finite-population chains and their relation to the deterministic dynamics generated by the quadratic stochastic operator \(V\).  The main points are as follows.  First, every subsequential weak limit of stationary empirical laws is invariant under the deterministic map \(V\).  Second, under uniform global attraction, every invariant empirical law concentrates exponentially near the globally attracting fixed point; strict positivity makes that invariant law unique.  Third, under the additional linear stability assumption, the stationary fluctuations at scale \(M^{-1/2}\) converge to the invariant Gaussian law of the linearized fluctuation recursion.

A deterministic equilibrium is a point \(r\in\Delta_d\) satisfying
\begin{equation}\label{eq:fixed-point}
  r=V(r),
  \qquad
  r_j=\sum_{h,k=1}^d c_{hk}^j r_hr_k,
  \qquad j=1,\ldots,d .
\end{equation}
Let
\[
  H:=T\Delta_d:=\left\{u\in\mathbb R^d:\sum_{j=1}^d u_j=0\right\}
\]
denote the tangent space of the simplex.  Since empirical compositions and deterministic orbits remain in \(\Delta_d\), all fluctuation variables belong to \(H\).

For an invariant law \(\pi_M\) on \(S_M\), we write
\[
  \mu_M:=\pi_M\circ \iota_M^{-1},
  \qquad
  \iota_M(N):=\frac{N}{M},
\]
for the induced invariant law of the empirical composition.

\subsection{Existence, uniqueness and deterministic invariance of subsequential limits}

\begin{proposition}
\label{prop:invariant-existence-uniqueness}
For every \(M\geq1\), the finite-state Markov chain with kernel \(K_M\) has at least one invariant probability law on \(S_M\).  If the tensor is strictly positive, namely if
\begin{equation*}\tag{P}\label{eq:strict-positivity-invariant-section}
  c_{hk}^j>0
  \qquad\text{for all }h,k,j,
\end{equation*}
then the invariant law is unique.  In that case the chain is irreducible and aperiodic.
\end{proposition}

\begin{proof}
The state space \(S_M\) is finite.  Hence every Markov kernel on \(S_M\) has at least one invariant probability law.

Assume now \eqref{eq:strict-positivity-invariant-section}.  For every \(x\in\Delta_d\) and every \(j\),
\[
  V_j(x)=\sum_{h,k=1}^d c_{hk}^j x_hx_k>0,
\]
because \(\sum_{h,k}x_hx_k=1\) and all coefficients \(c_{hk}^j\) are strictly positive.  Hence
\[
  K_M(N,L)
  =\frac{M!}{L_1!\cdots L_d!}
  \prod_{j=1}^d V_j(N/M)^{L_j}>0
\]
for all \(N,L\in S_M\).  Thus every state can reach every other state in one step, and the chain is irreducible.  Moreover \(K_M(N,N)>0\) for every \(N\), so the chain is aperiodic.  A finite irreducible Markov chain has a unique invariant probability law.
\end{proof}

The following lemma says that, on empirical compositions, the one-step transition operator converges uniformly to composition with the deterministic map \(V\).

\begin{lemma}
\label{lem:uniform-operator-consistency}
Let
\[
  \Delta_d^M:=\Delta_d\cap M^{-1}\mathbb N_0^d .
\]
For \(f\in C(\Delta_d)\) and \(x\in\Delta_d^M\), define
\[
  P_M^\Delta f(x)
  :=\mathbb E\left[f(x_{n+1}^M)\mid x_n^M=x\right].
\]
Then
\begin{equation}\label{eq:uniform-operator-consistency}
  \sup_{x\in\Delta_d^M}
  \left|P_M^\Delta f(x)-f(V(x))\right|
  \longrightarrow0
  \qquad\text{as }M\to\infty .
\end{equation}
\end{lemma}

\begin{proof}
Fix \(f\in C(\Delta_d)\).  Since \(\Delta_d\) is compact, \(f\) is uniformly continuous.  Let
\[
  \omega_f(\delta):=
  \sup\{|f(x)-f(y)|:x,y\in\Delta_d,\ \|x-y\|_2\leq\delta\}
\]
be its modulus of continuity.  Conditional on \(x_n^M=x\), the random vector \(x_{n+1}^M\) has mean \(V(x)\) and covariance \(M^{-1}\Sigma(V(x))\).  Hence
\[
  \mathbb E\left[\|x_{n+1}^M-V(x)\|_2^2\mid x_n^M=x\right]
  =\frac{1}{M}\operatorname{tr}\Sigma(V(x))
  \leq \frac{1}{M}.
\]
Therefore, by Markov's inequality, for every \(\delta>0\),
\[
  \mathbb P\left(
  \|x_{n+1}^M-V(x)\|_2>\delta
  \mid x_n^M=x
  \right)
  \leq \frac{1}{M\delta^2}.
\]
Consequently,
\[
\begin{aligned}
  \left|P_M^\Delta f(x)-f(V(x))\right|
  &\leq
  \omega_f(\delta)
  +2\|f\|_\infty
  \mathbb P\left(
  \|x_{n+1}^M-V(x)\|_2>\delta
  \mid x_n^M=x
  \right) \\
  &\leq
  \omega_f(\delta)+\frac{2\|f\|_\infty}{M\delta^2} .
\end{aligned}
\]
The bound is uniform in \(x\in\Delta_d^M\).  Taking first \(M\to\infty\) and then \(\delta\downarrow0\) proves \eqref{eq:uniform-operator-consistency}.
\end{proof}

\begin{theorem}
\label{thm:stationary-limits-are-deterministically-invariant}
Let \(\pi_M\) be any invariant law of the Markov chain on \(S_M\), and let \(\mu_M\) be the corresponding invariant law of the empirical composition.  If \(\mu_{M_k}\Rightarrow\mu\) weakly along some subsequence, then
\begin{equation}\label{eq:deterministic-invariance-limit}
  \mu=V_\#\mu,
\end{equation}
that is,
\begin{equation}\label{eq:deterministic-invariance-test-functions}
  \int_{\Delta_d} f(x)\,\mu(dx)
  =
  \int_{\Delta_d} f(V(x))\,\mu(dx)
  \qquad\text{for every }f\in C(\Delta_d).
\end{equation}
\end{theorem}

\begin{proof}
Since \(\pi_M\) is invariant, \(\mu_M\) is invariant for the empirical transition operator.  Hence for every \(f\in C(\Delta_d)\),
\[
  \int_{\Delta_d} f(x)\,\mu_M(dx)
  =
  \int_{\Delta_d} P_M^\Delta f(x)\,\mu_M(dx).
\]
By Lemma \ref{lem:uniform-operator-consistency},
\[
  \sup_{x\in\Delta_d^M}
  \left|P_M^\Delta f(x)-f(V(x))\right|\to0.
\]
Therefore,
\[
  \int f\,d\mu_M
  -
  \int f\circ V\,d\mu_M
  \longrightarrow0.
\]
Along the subsequence \(M_k\), weak convergence \(\mu_{M_k}\Rightarrow\mu\) gives
\[
  \int f\,d\mu_{M_k}\to\int f\,d\mu,
  \qquad
  \int f\circ V\,d\mu_{M_k}\to\int f\circ V\,d\mu,
\]
because \(f\circ V\) is continuous.  Thus \eqref{eq:deterministic-invariance-test-functions} follows.
\end{proof}

\begin{corollary}
\label{cor:weak-concentration-global-attractor}
Assume that \(r\in\Delta_d\) is globally attracting for \(V\), in the sense that
\begin{equation}\label{eq:pointwise-global-attraction}
  V^n(x)\longrightarrow r
  \qquad\text{for every }x\in\Delta_d .
\end{equation}
Then every weak limit of invariant empirical laws is \(\delta_r\).  In particular, if \eqref{eq:strict-positivity-invariant-section} holds and \(\pi_M\) denotes the unique invariant law, then
\begin{equation}\label{eq:weak-stationary-concentration}
  \mu_M\Rightarrow\delta_r .
\end{equation}
\end{corollary}

\begin{proof}
Let \(\mu\) be a subsequential weak limit.  By Theorem \ref{thm:stationary-limits-are-deterministically-invariant}, \(\mu=V_\#\mu\).  Hence, for every \(n\geq1\) and every \(f\in C(\Delta_d)\),
\[
  \int f(x)\,\mu(dx)
  =
  \int f(V^n(x))\,\mu(dx).
\]
By \eqref{eq:pointwise-global-attraction}, \(f(V^n(x))\to f(r)\) for every \(x\in\Delta_d\).  Since \(f\) is bounded, dominated convergence gives
\[
  \int f(x)\,\mu(dx)=f(r).
\]
Thus \(\mu=\delta_r\).  Since \(\Delta_d\) is compact, every sequence \(\mu_M\) has subsequential limits, and all of them are \(\delta_r\).  Therefore the whole sequence converges to \(\delta_r\).
\end{proof}

\subsection{Exponential concentration of invariant laws}

For the stationary central limit theorem below, weak convergence of \(\mu_M\) to \(\delta_r\) is not enough.  We need localization at the scale \(M^{-1/2}\).  The first step is an exponential concentration estimate.  We assume the following uniform version of global attraction.

\begin{assumption}
\label{ass:uniform-global-attraction}
There exists a fixed point \(r\in\Delta_d\) such that, for every
\(\varepsilon>0\), there is an integer \(T_\varepsilon\geq1\) satisfying
\begin{equation}\label{eq:uniform-global-attraction}
  \sup_{x\in\Delta_d}
  \|V^n(x)-r\|_\infty
  \leq \varepsilon,
  \qquad n\geq T_\varepsilon.
\end{equation}
\end{assumption}

\begin{theorem}
\label{thm:invariant-exponential-concentration}
Assume Assumption \ref{ass:uniform-global-attraction}.  For each $M$, let
\(\pi_M\) be any invariant law on \(S_M\), and let \(\mu_M\) be its empirical
push-forward.  Fix \(\varepsilon>0\).  Choose \(T\geq1\) such that
\[
  \sup_{x\in\Delta_d}\|V^T(x)-r\|_\infty\leq \frac{\varepsilon}{2},
\]
and let
\[
  A_T:=\sum_{s=0}^{T-1}L_\infty^s,
\]
where \(L_\infty\) is a Lipschitz constant of \(V\) in the \(\ell^\infty\) norm.  Then, for every \(M\geq1\),
\begin{equation}\label{eq:invariant-exponential-concentration}
  \mu_M\left(\left\{x\in\Delta_d:\|x-r\|_\infty>\varepsilon\right\}\right)
  \leq
  2dT\exp\left(-\frac{M\varepsilon^2}{2A_T^2}\right).
\end{equation}
\end{theorem}

\begin{proof}
Let the chain start from an arbitrary state \(N\in S_M\), and set \(v_0=N/M\), \(v_{n+1}=V(v_n)\).  Since the initial empirical composition is exactly \(v_0\), Theorem \ref{thm:concentration}, applied conditionally on \(X_0^M=N\), gives
\[
  \mathbb P_N\left(
  \max_{0\leq n\leq T}\|x_n^M-v_n\|_\infty>\frac{\varepsilon}{2}
  \right)
  \leq
  2dT\exp\left(-\frac{M\varepsilon^2}{2A_T^2}\right).
\]
In particular,
\[
  \mathbb P_N\left(
  \|x_T^M-V^T(N/M)\|_\infty>\frac{\varepsilon}{2}
  \right)
  \leq
  2dT\exp\left(-\frac{M\varepsilon^2}{2A_T^2}\right).
\]
By the choice of \(T\),
\[
  \|V^T(N/M)-r\|_\infty\leq \frac{\varepsilon}{2}.
\]
Therefore,
\[
  \mathbb P_N\left(
  \|x_T^M-r\|_\infty>\varepsilon
  \right)
  \leq
  2dT\exp\left(-\frac{M\varepsilon^2}{2A_T^2}\right),
\]
uniformly in \(N\in S_M\).

Now take \(X_0^M\) distributed according to the invariant law \(\pi_M\).  By stationarity, \(x_T^M\) has the same law \(\mu_M\) as \(x_0^M\).  Integrating the preceding bound with respect to \(\pi_M\) gives \eqref{eq:invariant-exponential-concentration}.
\end{proof}

\subsection{Linear stability and localization at the central-limit scale}

Let \(r\) be a fixed point of \(V\).  Since \(V\) is quadratic, its derivative at \(r\) is
\begin{equation}\label{eq:derivative-at-equilibrium}
  [DV(r)u]_j
  =
  \sum_{h,k=1}^d c_{hk}^j(u_hr_k+r_hu_k),
  \qquad j=1,\ldots,d .
\end{equation}
Moreover \(DV(r)H\subset H\).  Put
\begin{equation}\label{eq:A-linearized-equilibrium}
  A:=DV(r)|_H .
\end{equation}

\begin{definition}
\label{def:linearly-stable-equilibrium}
A fixed point \(r\) is called linearly stable if
\begin{equation}\label{eq:linear-stability}
  \rho(A)<1,
\end{equation}
where \(\rho(A)\) is the spectral radius of the linear operator \(A\) on \(H\).
\end{definition}

\begin{lemma}
\label{lem:local-contraction-from-stability}
Assume that \(r\) is linearly stable.  Then there exist a Hilbert norm \(\|\cdot\|_*\) on \(H\), constants \(q\in(0,1)\) and \(\delta>0\) such that
\begin{equation}\label{eq:local-contraction-star-norm}
  \|V(x)-r\|_*
  \leq
  q\|x-r\|_*
\end{equation}
whenever \(x\in\Delta_d\) and \(\|x-r\|_*\leq\delta\).
\end{lemma}

\begin{proof}
Choose \(a\) such that \(\rho(A)<a<1\).  Since \(\rho(A/a)<1\), the series
\[
  P:=\sum_{m=0}^\infty a^{-2m}(A^m)^{\mathsf T}A^m
\]
converges on \(H\) and defines a positive definite operator.  Let
\[
  \|u\|_*^2:=\langle Pu,u\rangle,
  \qquad u\in H.
\]
Then
\[
  A^{\mathsf T}PA
  =
  a^2\sum_{m=1}^\infty a^{-2m}(A^m)^{\mathsf T}A^m
  \leq a^2P,
\]
and therefore
\[
  \|Au\|_*\leq a\|u\|_*,
  \qquad u\in H.
\]

Since \(V\) is a polynomial map and \(V(r)=r\), Taylor's formula gives
\[
  V(r+u)-r=Au+R(u),
  \qquad
  \|R(u)\|_* = O(\|u\|_*^2)
\]
as \(u\to0\) in \(H\).  Choose \(q\) with \(a<q<1\).  For \(\delta>0\) sufficiently small,
\[
  \|R(u)\|_*\leq(q-a)\|u\|_*
  \qquad\text{whenever }\|u\|_*\leq\delta .
\]
Thus
\[
  \|V(r+u)-r\|_*
  \leq
  \|Au\|_*+\|R(u)\|_*
  \leq
  q\|u\|_* .
\]
Taking \(u=x-r\) proves the lemma.
\end{proof}

\begin{proposition}
\label{prop:stationary-second-moment-localization}
Assume uniform global attraction in the sense of Assumption
\ref{ass:uniform-global-attraction} and linear stability
\eqref{eq:linear-stability}.  For each $M$, let \(X^M\) have any invariant law
\(\pi_M\), and write \(\bar x^M=X^M/M\).  Then there is a finite constant
\(C\), independent of the choice of invariant law, such that, for all
sufficiently large \(M\),
\begin{equation}\label{eq:stationary-second-moment-bound-star}
  \mathbb E_{\pi_M}\left[\|\bar x^M-r\|_*^2\right]
  \leq \frac{C}{M}.
\end{equation}
Consequently,
\begin{equation}\label{eq:stationary-second-moment-bound-euclidean}
  \mathbb E_{\pi_M}\left[\|\bar x^M-r\|_2^2\right]
  =O(M^{-1}),
\end{equation}
and the family
\begin{equation}\label{eq:stationary-fluctuation-tightness}
  Z^M:=\sqrt M(\bar x^M-r)
\end{equation}
is tight in \(H\).
\end{proposition}

\begin{proof}
Let \(Y^M\) denote one step of the chain starting from \(X^M\), and set
\[
  \bar y^M:=\frac{Y^M}{M},
  \qquad
  \eta^M:=\bar y^M-V(\bar x^M).
\]
By stationarity, \(\bar y^M\) and \(\bar x^M\) have the same law.  Moreover,
\[
  \mathbb E[\eta^M\mid \bar x^M]=0.
\]
Since all norms on the finite-dimensional space \(H\) are equivalent, there is a constant \(C_*\) such that
\[
  \|u\|_*^2\leq C_*\|u\|_2^2,
  \qquad u\in H.
\]
Using the conditional covariance formula,
\[
  \mathbb E[\|\eta^M\|_*^2\mid \bar x^M]
  \leq
  C_*\mathbb E[\|\eta^M\|_2^2\mid \bar x^M]
  \leq \frac{C_*}{M}.
\]
Let
\[
  m_M:=\mathbb E_{\pi_M}\left[\|\bar x^M-r\|_*^2\right].
\]
Using stationarity and the Hilbert structure of \(\|\cdot\|_*\),
\[
\begin{aligned}
  m_M
  &=\mathbb E\left[\|\bar y^M-r\|_*^2\right] \\
  &=\mathbb E\left[\|V(\bar x^M)-r+\eta^M\|_*^2\right] \\
  &=\mathbb E\left[\|V(\bar x^M)-r\|_*^2\right]
    +\mathbb E\left[\|\eta^M\|_*^2\right],
\end{aligned}
\]
because the cross term has conditional expectation zero.

Let \(q\in(0,1)\) and \(\delta>0\) be as in Lemma \ref{lem:local-contraction-from-stability}, and put
\[
  B_\delta:=\{x\in\Delta_d:\|x-r\|_*\leq\delta\}.
\]
Let also
\[
  D_*:=\sup_{x\in\Delta_d}\|x-r\|_*<\infty.
\]
On \(B_\delta\) we have
\[
  \|V(x)-r\|_*^2\leq q^2\|x-r\|_*^2,
\]
whereas on \(B_\delta^c\) we only use the trivial bound
\[
  \|V(x)-r\|_*^2\leq D_*^2.
\]
Therefore,
\[
  \mathbb E\left[\|V(\bar x^M)-r\|_*^2\right]
  \leq
  q^2m_M+D_*^2\mu_M(B_\delta^c).
\]
By norm equivalence and Theorem \ref{thm:invariant-exponential-concentration}, there are constants \(C_1,c_1>0\) such that
\[
  \mu_M(B_\delta^c)\leq C_1e^{-c_1M}.
\]
Combining the estimates gives
\[
  m_M
  \leq
  q^2m_M+D_*^2C_1e^{-c_1M}+\frac{C_*}{M}.
\]
Thus
\[
  m_M
  \leq
  \frac{D_*^2C_1e^{-c_1M}+C_*/M}{1-q^2}
  \leq \frac{C}{M}
\]
for all sufficiently large \(M\).  This proves \eqref{eq:stationary-second-moment-bound-star}.  The Euclidean estimate follows again by norm equivalence.  Tightness of \(Z^M\) follows from Markov's inequality.
\end{proof}

\subsection{Stationary central limit theorem}

Define
\begin{equation}\label{eq:stationary-noise-covariance}
  \Sigma(r):=\operatorname{diag}(r)-rr^{\mathsf T}.
\end{equation}
The matrix \(\Sigma(r)\) is nonnegative definite and maps into \(H\), since \(\Sigma(r)\mathbf 1=0\).  Because \(\rho(A)<1\), the series
\begin{equation}\label{eq:stationary-lyapunov-series}
  \Gamma
  :=
  \sum_{m=0}^\infty A^m\Sigma(r)(A^{\mathsf T})^m
\end{equation}
converges on \(H\).  Equivalently, \(\Gamma\) is the unique nonnegative solution on \(H\) of the discrete Lyapunov equation
\begin{equation}\label{eq:lyapunov}
  \Gamma=A\Gamma A^{\mathsf T}+\Sigma(r).
\end{equation}
Here \(A^{\mathsf T}\) denotes the transpose of \(A\) with respect to the Euclidean inner product on \(H\).

\begin{theorem}
\label{thm:stationary-clt}
Assume uniform global attraction in the sense of Assumption
\ref{ass:uniform-global-attraction} and linear stability
\eqref{eq:linear-stability}.  For each $M$, let \(X^M\) have any invariant law
\(\pi_M\).  Then
\begin{equation}\label{eq:stationary-clt}
  \sqrt M\left(\frac{X^M}{M}-r\right)
  \Rightarrow
  \mathcal N_H(0,\Gamma),
\end{equation}
where \(\Gamma\) is given by \eqref{eq:stationary-lyapunov-series}, or equivalently by \eqref{eq:lyapunov}.
\end{theorem}

\begin{proof}
Let
\[
  \bar x^M:=\frac{X^M}{M},
  \qquad
  Z^M:=\sqrt M(\bar x^M-r),
\]
where \(X^M\sim\pi_M\).  By Proposition \ref{prop:stationary-second-moment-localization}, the family \((Z^M)_{M\geq1}\) is tight in \(H\).

Let \(Y^M\) be one step of the chain started from \(X^M\), and define
\[
  \bar y^M:=\frac{Y^M}{M},
  \qquad
  \widetilde Z^M:=\sqrt M(\bar y^M-r).
\]
By stationarity,
\begin{equation}\label{eq:stationary-same-law-Z}
  \widetilde Z^M\stackrel{d}{=} Z^M .
\end{equation}
Conditionally on \(\bar x^M\), the vector \(Y^M\) is multinomial with parameter \(V(\bar x^M)\).  Hence
\begin{equation}\label{eq:stationary-fluctuation-decomposition}
  \widetilde Z^M
  =
  \sqrt M\left(V\left(r+\frac{Z^M}{\sqrt M}\right)-r\right)
  +\xi^M,
\end{equation}
where
\begin{equation}\label{eq:stationary-noise-definition}
  \xi^M
  :=
  \sqrt M\left(\bar y^M-V(\bar x^M)\right)
\end{equation}
satisfies \(\mathbb E[\xi^M\mid Z^M]=0\).

Define the bilinear map
\[
  B_j(u,w):=\sum_{h,k=1}^d c_{hk}^j u_hw_k,
  \qquad j=1,\ldots,d .
\]
Using the exact quadratic Taylor expansion from Lemma \ref{lem:exact-quadratic-taylor},
\begin{equation}\label{eq:stationary-linearization}
  \sqrt M\left(V\left(r+\frac{Z^M}{\sqrt M}\right)-r\right)
  =
  AZ^M+R_M,
\end{equation}
where
\begin{equation}\label{eq:stationary-remainder}
  R_M=\frac{1}{\sqrt M}B(Z^M,Z^M).
\end{equation}
Since \(Z^M\) is tight and \(B\) is continuous bilinear, \(R_M\to0\) in probability.

Take an arbitrary subsequence.  By tightness, it has a further subsequence, still denoted by \(M\), such that
\[
  Z^M\Rightarrow Z
\]
for some \(H\)-valued random vector \(Z\).  We identify the law of \(Z\).

Let \(\theta\in H\).  Conditionally on \(Z^M\), the characteristic function of \(\xi^M\) is the characteristic function of the centered multinomial fluctuation with parameter
\[
  p_M:=V\left(r+\frac{Z^M}{\sqrt M}\right).
\]
Since \(Z^M\) is tight, \(Z^M/\sqrt M\to0\) in probability, and therefore \(p_M\to V(r)=r\) in probability.  Lemma \ref{lem:uniform-multinomial-cf} gives the uniform expansion
\[
  \mathbb E\left[\exp(i\theta^{\mathsf T}\xi^M)\mid Z^M\right]
  \longrightarrow
  \exp\left(-\frac12\theta^{\mathsf T}\Sigma(r)\theta\right)
\]
in probability and hence in \(L^1\), because the conditional characteristic functions are bounded by one.

Combining \eqref{eq:stationary-same-law-Z}, \eqref{eq:stationary-fluctuation-decomposition} and \eqref{eq:stationary-linearization}, we get
\[
\begin{aligned}
  \mathbb E e^{i\theta^{\mathsf T}Z^M}
  &=\mathbb E e^{i\theta^{\mathsf T}\widetilde Z^M} \\
  &=\mathbb E\left[
     e^{i\theta^{\mathsf T}(AZ^M+R_M)}
     \mathbb E\left(e^{i\theta^{\mathsf T}\xi^M}\mid Z^M\right)
     \right].
\end{aligned}
\]
Passing to the subsequential limit yields
\begin{equation}\label{eq:stationary-limit-characteristic-equation}
  \varphi_Z(\theta)
  =
  \varphi_Z(A^{\mathsf T}\theta)
  \exp\left(-\frac12\theta^{\mathsf T}\Sigma(r)\theta\right),
  \qquad \theta\in H,
\end{equation}
where \(\varphi_Z(\theta)=\mathbb E e^{i\theta^{\mathsf T}Z}\).

Iterating \eqref{eq:stationary-limit-characteristic-equation} gives, for every \(n\geq1\),
\[
  \varphi_Z(\theta)
  =
  \varphi_Z((A^{\mathsf T})^n\theta)
  \exp\left(
  -\frac12
  \sum_{m=0}^{n-1}
  \theta^{\mathsf T}A^m\Sigma(r)(A^{\mathsf T})^m\theta
  \right).
\]
Since \(\rho(A)<1\), \((A^{\mathsf T})^n\theta\to0\).  Hence
\[
  \varphi_Z((A^{\mathsf T})^n\theta)\to1.
\]
Letting \(n\to\infty\) and using \eqref{eq:stationary-lyapunov-series}, we obtain
\[
  \varphi_Z(\theta)
  =
  \exp\left(-\frac12\theta^{\mathsf T}\Gamma\theta\right),
  \qquad \theta\in H.
\]
Therefore \(Z\) has the centered Gaussian law \(\mathcal N_H(0,\Gamma)\).

Every subsequential limit of \(Z^M\) is the same Gaussian law.  Hence the whole sequence converges, which proves \eqref{eq:stationary-clt}.
\end{proof}

\paragraph{Biological interpretation.}
The stationary central limit theorem quantifies the finite-population
fluctuations around a stable deterministic composition.  Under its uniform
global-attraction and linear-stability assumptions, the fixed point \(r\)
represents the infinite-population prediction for the long-run type
frequencies.  In a population of finite size \(M\), the empirical composition
forms a random cloud around \(r\).  Theorem~\ref{thm:stationary-clt} shows that
the radius of this cloud is of order \(M^{-1/2}\), and that its asymptotic shape
is Gaussian with covariance matrix \(\Gamma\), determined by the restriction
\(A=DV(r)|_H\) and the multinomial sampling covariance at \(r\).

Thus the Lyapunov equation
\[
  \Gamma=A\Gamma A^{\mathsf T}
  +\operatorname{diag}(r)-rr^{\mathsf T}
\]
has a biological interpretation: the second term is the new sampling variation
introduced in each generation, while the linear term describes how the
heredity dynamics propagates and damps previous fluctuations.  The entries of
\(\Gamma\) measure the asymptotic variances and covariances of type frequencies
near equilibrium.  This regime is most appropriate when types can be
continually regenerated, as under mutation or strictly positive heredity; it is
distinct from boundary-dominated regimes in which fixation or absorption
controls the long-time behavior.

\begin{remark}
The limiting stationary fluctuation is the invariant law of the stable Gaussian autoregression
\[
  Z_{n+1}=AZ_n+\xi_{n+1},
  \qquad
  \xi_{n+1}\sim\mathcal N_H(0,\Sigma(r)),
\]
with independent innovations.  Its stationary covariance satisfies
\[
  \Gamma=A\Gamma A^{\mathsf T}+\Sigma(r),
\]
because one step of the recursion transforms covariance by
\[
  \Gamma\mapsto A\Gamma A^{\mathsf T}+\Sigma(r).
\]
The stability condition \(\rho(A)<1\) is exactly what makes this covariance finite and unique.
\end{remark}

\begin{remark}
If \(V\) has several attracting fixed points or more complicated attracting sets, Theorem \ref{thm:stationary-limits-are-deterministically-invariant} remains valid: every subsequential limit of stationary empirical laws must be invariant for the deterministic map.  In that case the large-\(M\) invariant laws may concentrate on several deterministic invariant components, and the weights are typically determined by rare transitions between their basins of attraction.  This leads to a metastability problem rather than a single Gaussian stationary approximation.
\end{remark}

\section{Examples}
\label{sec:examples}

\subsection{Mendelian random mating}
\label{subsec:mendelian-random-mating}

The classical Hardy--Weinberg genotype recursion is a basic biological example
of the present construction.  Consider one diploid locus with two alleles,
$A$ and $a$, and take the three types to be
\[
  1=AA,
  \qquad 2=Aa,
  \qquad 3=aa .
\]
Let
\[
  u_1=1,
  \qquad u_2=\frac12,
  \qquad u_3=0,
\]
where $u_h$ is the probability that a parent of genotype $h$ transmits allele
$A$.  Under Mendelian segregation and random mating, the heredity coefficients
are
\begin{align*}
  c_{hk}^1 &= u_hu_k,\\
  c_{hk}^2 &= u_h(1-u_k)+(1-u_h)u_k,\\
  c_{hk}^3 &= (1-u_h)(1-u_k).
\end{align*}
They are nonnegative and sum to one for each ordered parental pair $(h,k)$.
If
\[
  p_A(x)=x_1+\frac12x_2
\]
is the allele-$A$ frequency, then the corresponding QSO is
\begin{equation}\label{eq:mendelian-HW-map}
  V(x)=\left(p_A(x)^2,\;2p_A(x)(1-p_A(x)),\;(1-p_A(x))^2\right).
\end{equation}
Thus the deterministic QSO sends any genotype distribution to the
Hardy--Weinberg proportions with the same allele frequency after one generation
\cite{Hardy1908,Ewens2004}.

The finite-population chain gives the associated stochastic random-mating model:
conditional on the current genotype counts $N$, the next generation is
\[
  X_{n+1}^M\mid X_n^M=N
  \sim
  \operatorname{Multinomial}
  \left(M,
  \left(p_A(N/M)^2,\;2p_A(N/M)(1-p_A(N/M)),\;(1-p_A(N/M))^2\right)
  \right).
\]
Therefore deterministic Hardy--Weinberg proportions describe the conditional
mean of the next generation, while multinomial sampling describes finite
population drift around those proportions.  The monomorphic states $M e_1$ and
$M e_3$ are absorbing, corresponding to fixation of allele $A$ or allele $a$.
The heterozygote state is not absorbing because $Aa\times Aa$ matings can
produce all three genotypes.

\subsection{Neutral inheritance and noncommuting limits}
\label{subsec:neutral-inheritance}

Another useful benchmark is the neutral heredity tensor
\begin{equation}\label{eq:neutral-tensor}
  c_{hk}^j=\frac12\mathbf 1_{\{j=h\}}+\frac12\mathbf 1_{\{j=k\}}.
\end{equation}
Then
\[
  V_j(x)=\frac12x_j\sum_{k=1}^d x_k+\frac12x_j\sum_{h=1}^d x_h=x_j,
\]
so $V$ is the identity map on $\Delta_d$.  The deterministic QSO is regular and
every point of the simplex is a fixed point.  The finite-population chain,
however, is the neutral multinomial Wright--Fisher chain
\[
  X_{n+1}^M\mid X_n^M=N
  \sim \operatorname{Multinomial}(M,N/M).
\]
The coordinate processes $x_{n,j}^M$ are bounded martingales, and the finite
chain is eventually absorbed at one of the monomorphic states $M e_1,\ldots,M
 e_d$.  The probability of absorption at $M e_j$ is the initial frequency
$x_{0,j}^M$.

Consequently, if $x_0^M\to x_0$, the two natural limits need not commute:
\[
  \lim_{n\to\infty}\lim_{M\to\infty}\mathcal L(x_n^M)=\delta_{x_0},
\]
whereas
\[
  \lim_{M\to\infty}\lim_{n\to\infty}\mathcal L(x_n^M)
  =\sum_{j=1}^d x_{0,j}\,\delta_{e_j}.
\]
Thus deterministic regularity of the QSO does not imply pathwise convergence of
the finite population to the same deterministic limit.  Finite-population
recurrence, absorption, and fixation are controlled by the support graph and by
sampling noise.

\subsection{A two-type model}
\label{subsec:two-type-model}

We now specialize the construction to the case $d=2$.  Write
\[
  x=x_1,
  \qquad
  x_2=1-x,
  \qquad
  x\in[0,1].
\]
Let
\[
  a:=c_{11}^1,
  \qquad
  c:=c_{22}^1,
  \qquad
  b:=\frac12\left(c_{12}^1+c_{21}^1\right).
\]
If the interaction tensor is symmetric in the two parent indices, then
$c_{12}^1=c_{21}^1=b$.  In the general ordered case, only the average
$(c_{12}^1+c_{21}^1)/2$ enters the one-dimensional first-coordinate dynamics.
Since each $c_{hk}^1$ is a probability, we have
\[
  a,b,c\in[0,1].
\]
The first coordinate of the quadratic stochastic operator is
\begin{equation}\label{eq:two-type-p-definition}
  p(x):=V_1(x)
  =a x^2+2b x(1-x)+c(1-x)^2,
  \qquad 0\leq x\leq 1.
\end{equation}
The second coordinate is determined by stochasticity:
\[
  V_2(x,1-x)=1-p(x).
\]
Thus the deterministic quadratic system is the scalar recursion
\begin{equation}\label{eq:two-type-deterministic-recursion}
  x_{n+1}=p(x_n).
\end{equation}

It is useful to write $p$ in polynomial form. Expanding
\eqref{eq:two-type-p-definition},
\begin{equation}\label{eq:two-type-expanded-p}
  p(x)
  =c+2(b-c)x+(a-2b+c)x^2.
\end{equation}
Set
\begin{equation}\label{eq:two-type-alpha-beta}
  \alpha:=a-2b+c,
  \qquad
  \beta:=2(b-c).
\end{equation}
Then
\[
  p(x)=c+\beta x+\alpha x^2,
\]
and
\begin{equation}\label{eq:two-type-derivatives}
  p'(x)=\beta+2\alpha x
  =2(b-c)+2(a-2b+c)x,
  \qquad
  p''(x)=2\alpha.
\end{equation}
Since $p'$ is affine, the Lipschitz constant of $p$ on $[0,1]$ is
\begin{equation}\label{eq:two-type-Lipschitz}
  L:=\sup_{0\leq x\leq 1}|p'(x)|
  =\max\{|p'(0)|,|p'(1)|\}
  =2\max\{|b-c|,|a-b|\}.
\end{equation}
In particular, because $a,b,c\in[0,1]$, one always has $L\leq2$.

\subsubsection{The finite-population chain}

Let
\[
  I_n^M:=X_n^{M,1}
\]
be the number of type-$1$ individuals at time $n$. Since the total population
size is fixed and equal to $M$,
\[
  X_n^M=(I_n^M,M-I_n^M),
  \qquad
  I_n^M\in\{0,1,\ldots,M\}.
\]
The empirical frequency of type $1$ is
\[
  x_n^M:=\frac{I_n^M}{M}.
\]
By the multinomial transition rule, the first coordinate has the binomial
transition law
\begin{equation}\label{eq:two-type-binomial-kernel}
  \mathbb P\left(I_{n+1}^M=\ell\mid I_n^M=i\right)
  =
  \binom{M}{\ell}
  p\left(\frac{i}{M}\right)^\ell
  \left(1-p\left(\frac{i}{M}\right)\right)^{M-\ell},
  \qquad 0\leq i,\ell\leq M.
\end{equation}
Equivalently,
\begin{equation}\label{eq:two-type-binomial-law}
  I_{n+1}^M\mid I_n^M=i
  \sim
  \operatorname{Binomial}\left(M,p\left(\frac{i}{M}\right)\right).
\end{equation}
Thus the two-type model is a one-dimensional Markov chain on
$\{0,1,\ldots,M\}$, but it is not a nearest-neighbour birth-death chain: in one
step it can jump from $i$ to any value $\ell$ with positive binomial
probability, whenever the success probability lies in $(0,1)$.

\subsubsection{Fixed points}

A deterministic equilibrium is a point $r\in[0,1]$ satisfying
\begin{equation}\label{eq:two-type-fixed-point-equation}
  r=p(r).
\end{equation}
Equivalently, with $F(x):=p(x)-x$,
\begin{equation}\label{eq:two-type-F-equation}
  F(x)=\alpha x^2+(2b-2c-1)x+c,
\end{equation}
so the fixed points are the zeros of the quadratic polynomial $F$. Since
\[
  F(0)=c\geq0,
  \qquad
  F(1)=a-1\leq0,
\]
the intermediate value theorem implies that at least one fixed point belongs to
$[0,1]$.

If $\alpha\neq0$, the roots of \eqref{eq:two-type-F-equation} are
\begin{equation}\label{eq:two-type-fixed-roots}
  r_{\pm}
  =
  \frac{1-2b+2c
  \pm
  \sqrt{(1-2b+2c)^2-4c(a-2b+c)}}
  {2(a-2b+c)}.
\end{equation}
The fixed points in $[0,1]$ are precisely those of the two values
$r_\pm$ that lie in $[0,1]$. If $\alpha=0$, then the fixed-point equation is
linear:
\begin{equation}\label{eq:two-type-linear-fixed}
  (2b-2c-1)x+c=0.
\end{equation}
If $1-2b+2c\neq0$, the unique fixed point is
\begin{equation}\label{eq:two-type-linear-root}
  r=\frac{c}{1-2b+2c}.
\end{equation}
The remaining degenerate case is
\[
  \alpha=0,
  \qquad
  1-2b+2c=0.
\]
Under the constraints $a,b,c\in[0,1]$, this occurs exactly when
\[
  a=1,
  \qquad
  b=\frac12,
  \qquad
  c=0,
\]
and then $p(x)=x$ for every $x\in[0,1]$. Hence every point of $[0,1]$ is a
fixed point. This is the neutral case.

If $c>0$ and $a<1$, then $F(0)>0$ and $F(1)<0$. Since $F$ is quadratic, there
is exactly one root in $(0,1)$. Thus in the strictly interior boundary case
$p(0)>0$ and $p(1)<1$, the deterministic system has a unique interior fixed
point.

\subsubsection{Local stability}

Let $r$ be a fixed point of $p$. Its multiplier is
\begin{equation}\label{eq:two-type-multiplier}
  \lambda:=p'(r)
  =2(b-c)+2(a-2b+c)r.
\end{equation}
The usual one-dimensional stability criterion applies:
\begin{equation}\label{eq:two-type-stability-criterion}
  |\lambda|<1
  \quad\Longrightarrow\quad
  r\text{ is locally attracting,}
\end{equation}
whereas, for an interior fixed point,
\begin{equation}\label{eq:two-type-instability-criterion}
  |\lambda|>1
  \quad\Longrightarrow\quad
  r\text{ is locally repelling.}
\end{equation}
Indeed, if $|p'(r)|<1$, choose $q<1$ and a neighbourhood $U$ of $r$ such that
$|p'(y)|\leq q$ for all $y\in U$. Then, by the mean value theorem,
\[
  |p(x)-r|
  =|p(x)-p(r)|
  \leq q|x-r|,
  \qquad x\in U.
\]
Thus every deterministic orbit starting sufficiently close to $r$ remains near
$r$ and converges to $r$ geometrically. If $r\in(0,1)$ and $|p'(r)|>1$, then
one can choose $q>1$ and a neighbourhood $U$ of $r$ such that
$|p'(y)|\geq q$ for all $y\in U$. Hence, as long as the orbit remains in
$U$,
\[
  |p(x)-r|
  \geq q|x-r|,
\]
so nontrivial points sufficiently close to $r$ are pushed away from $r$.
The boundary case is interpreted one-sidedly.

The boundary fixed points have particularly simple criteria. Since
\[
  p(0)=c,
  \qquad
  p(1)=a,
\]
the point $0$ is a fixed point if and only if $c=0$, and the point $1$ is a
fixed point if and only if $a=1$. If $c=0$, then
\[
  p'(0)=2b,
\]
so $0$ is locally attracting from the right if $b<1/2$ and repelling if
$b>1/2$. If $a=1$, then
\[
  p'(1)=2(1-b),
\]
so $1$ is locally attracting from the left if $b>1/2$ and repelling if
$b<1/2$.

A useful special case is
\[
  a=1,
  \qquad
  c=0.
\]
Then both boundary points are fixed and
\begin{equation}\label{eq:two-type-no-mutation-difference}
  p(x)-x=(2b-1)x(1-x).
\end{equation}
Therefore, when $b>1/2$, the deterministic dynamics favours type $1$ and
pushes interior points toward $1$; when $b<1/2$, it favours type $2$ and pushes
interior points toward $0$; and when $b=1/2$, $p(x)=x$ for all $x$.

\subsubsection{Boundary behaviour of the finite chain}

The finite-population boundary states are $0$ and $M$, corresponding to
extinction of type $1$ and type $2$, respectively. From
\eqref{eq:two-type-binomial-kernel},
\[
  \mathbb P(I_{n+1}^M=\ell\mid I_n^M=0)
  =
  \binom{M}{\ell}c^\ell(1-c)^{M-\ell}.
\]
Consequently, the state $0$ is closed, equivalently absorbing, if and only if
$c=0$. Similarly,
\[
  \mathbb P(I_{n+1}^M=\ell\mid I_n^M=M)
  =
  \binom{M}{\ell}a^\ell(1-a)^{M-\ell},
\]
so the state $M$ is closed if and only if $a=1$.

If
\begin{equation}\label{eq:two-type-strict-positive}
  0<a,b,c<1,
\end{equation}
then $p(x)\in(0,1)$ for every $x\in[0,1]$. Hence
\[
  \mathbb P(I_{n+1}^M=\ell\mid I_n^M=i)>0
  \qquad
  \text{for all }0\leq i,\ell\leq M.
\]
Therefore the finite chain is irreducible and aperiodic. In particular, it has
a unique invariant law $\pi_M$ on $\{0,1,\ldots,M\}$.

If $c=0$ and $a=1$, then both boundary states are absorbing. Provided
$p(i/M)\in(0,1)$ for every $i=1,\ldots,M-1$, every interior state can reach
both boundaries with positive probability, since
\[
  \mathbb P(I_{n+1}^M=0\mid I_n^M=i)
  =\left(1-p(i/M)\right)^M>0,
\]
and
\[
  \mathbb P(I_{n+1}^M=M\mid I_n^M=i)
  =p(i/M)^M>0.
\]
Thus the finite chain is eventually absorbed at one of the two monomorphic
states. The deterministic direction of motion is described by
\eqref{eq:two-type-no-mutation-difference}, but the finite chain still has
random absorption due to sampling fluctuations.

\subsubsection{Conditional moments}

Fix $i\in\{0,1,\ldots,M\}$ and write
\[
  q_i:=p\left(\frac{i}{M}\right).
\]
By \eqref{eq:two-type-binomial-law},
\[
  I_{n+1}^M\mid I_n^M=i
  \sim
  \operatorname{Binomial}(M,q_i).
\]
Therefore
\begin{equation}\label{eq:two-type-conditional-mean-I}
  \mathbb E[I_{n+1}^M\mid I_n^M=i]
  =M q_i,
\end{equation}
\begin{equation}\label{eq:two-type-conditional-var-I}
  \operatorname{Var}(I_{n+1}^M\mid I_n^M=i)
  =M q_i(1-q_i),
\end{equation}
and
\begin{equation}\label{eq:two-type-conditional-second-I}
  \mathbb E[(I_{n+1}^M)^2\mid I_n^M=i]
  =M^2q_i^2+M q_i(1-q_i).
\end{equation}
For the empirical frequency $x_n^M=I_n^M/M$, these identities become
\begin{equation}\label{eq:two-type-conditional-mean-x}
  \mathbb E[x_{n+1}^M\mid x_n^M]
  =p(x_n^M),
\end{equation}
\begin{equation}\label{eq:two-type-conditional-var-x}
  \operatorname{Var}(x_{n+1}^M\mid x_n^M)
  =\frac1M p(x_n^M)(1-p(x_n^M)),
\end{equation}
and
\begin{equation}\label{eq:two-type-conditional-second-x}
  \mathbb E[(x_{n+1}^M)^2\mid x_n^M]
  =p(x_n^M)^2+\frac1M p(x_n^M)(1-p(x_n^M)).
\end{equation}
Thus the random recursion may be written as
\begin{equation}\label{eq:two-type-noise-recursion}
  x_{n+1}^M=p(x_n^M)+\eta_{n+1}^M,
  \qquad
  \mathbb E[\eta_{n+1}^M\mid\mathcal F_n^M]=0,
\end{equation}
with
\begin{equation}\label{eq:two-type-noise-variance}
  \mathbb E[(\eta_{n+1}^M)^2\mid\mathcal F_n^M]
  =\frac1M p(x_n^M)(1-p(x_n^M))
  \leq\frac1{4M}.
\end{equation}

\subsubsection{Finite-horizon law of large numbers and concentration}

Let $(v_n)_{n\geq0}$ be the deterministic orbit
\begin{equation}\label{eq:two-type-v-orbit}
  v_{n+1}=p(v_n),
  \qquad v_0\in[0,1].
\end{equation}
Using \eqref{eq:two-type-noise-recursion},
\[
  x_{n+1}^M-v_{n+1}
  =p(x_n^M)-p(v_n)+\eta_{n+1}^M.
\]
Since $p$ is Lipschitz with constant $L$ from
\eqref{eq:two-type-Lipschitz},
\begin{equation}\label{eq:two-type-error-recursion}
  |x_{n+1}^M-v_{n+1}|
  \leq
  L|x_n^M-v_n|+|\eta_{n+1}^M|.
\end{equation}
Iterating this inequality gives, for $1\leq n\leq T$,
\begin{equation}\label{eq:two-type-gronwall}
  |x_n^M-v_n|
  \leq
  L^n|x_0^M-v_0|
  +
  \sum_{r=1}^n L^{n-r}|\eta_r^M|.
\end{equation}
Define
\begin{equation}\label{eq:two-type-AT-BT}
  A_T:=\sum_{r=0}^{T-1}L^r,
  \qquad
  B_T:=\max_{0\leq r\leq T}L^r.
\end{equation}
Conditionally on $\mathcal F_{n-1}^M$, the variable $x_n^M$ is the average of
$M$ Bernoulli random variables with success probability $p(x_{n-1}^M)$.
Hoeffding's inequality therefore gives
\begin{equation}\label{eq:two-type-Hoeffding}
  \mathbb P\left(|\eta_n^M|>u\mid\mathcal F_{n-1}^M\right)
  \leq 2e^{-2Mu^2},
  \qquad u>0.
\end{equation}
Consequently, for every $\varepsilon>0$ and every $\delta\geq0$ such that
$B_T\delta<\varepsilon$,
\begin{equation}\label{eq:two-type-concentration-general}
\begin{aligned}
  &\mathbb P\left(
  \max_{0\leq n\leq T}|x_n^M-v_n|>\varepsilon
  \right) \\
  &\qquad\leq
  \mathbb P\left(|x_0^M-v_0|>\delta\right)
  +2T\exp\left\{-2M
  \left(\frac{\varepsilon-B_T\delta}{A_T}\right)^2\right\}.
\end{aligned}
\end{equation}
In particular, if $x_0^M=v_0$ (for a population size $M$ such that
$v_0\in M^{-1}\mathbb N_0$), then
\begin{equation}\label{eq:two-type-concentration-exact-initial}
  \mathbb P\left(
  \max_{0\leq n\leq T}|x_n^M-v_n|>\varepsilon
  \right)
  \leq
  2T\exp\left\{-\frac{2M\varepsilon^2}{A_T^2}\right\}.
\end{equation}
Hence, for every fixed $T$,
\begin{equation}\label{eq:two-type-LLN}
  \max_{0\leq n\leq T}|x_n^M-v_n|
  \longrightarrow 0
  \qquad\text{in probability as }M\to\infty,
\end{equation}
provided $x_0^M\to v_0$ in probability.

\subsubsection{Fluctuations}

Define the fluctuation process
\[
  Z_n^M:=\sqrt M\,(x_n^M-v_n).
\]
Since $p$ is quadratic, Taylor's formula is exact:
\begin{equation}\label{eq:two-type-exact-Taylor}
  p(x)-p(y)=p'(y)(x-y)+\alpha(x-y)^2,
\end{equation}
where $\alpha=a-2b+c$. Therefore
\begin{align}
  Z_{n+1}^M
  &=\sqrt M\bigl(p(x_n^M)-p(v_n)\bigr)
    +\sqrt M\eta_{n+1}^M \notag \\
  &=p'(v_n)Z_n^M
    +\frac{\alpha}{\sqrt M}(Z_n^M)^2
    +\xi_{n+1}^M,
  \label{eq:two-type-fluctuation-recursion}
\end{align}
where
\[
  \xi_{n+1}^M:=\sqrt M\eta_{n+1}^M.
\]
Conditionally on $\mathcal F_n^M$,
\[
  \mathbb E[\xi_{n+1}^M\mid\mathcal F_n^M]=0,
\]
and
\begin{equation}\label{eq:two-type-xi-variance}
  \operatorname{Var}(\xi_{n+1}^M\mid\mathcal F_n^M)
  =p(x_n^M)(1-p(x_n^M)).
\end{equation}
By the law of large numbers, $x_n^M\to v_n$ in probability on every fixed time
horizon. Hence the conditional variance in \eqref{eq:two-type-xi-variance}
converges in probability to
\[
  p(v_n)(1-p(v_n))=v_{n+1}(1-v_{n+1}).
\]
The conditional central limit theorem for the binomial distribution gives
\[
  \xi_{n+1}^M
  \Rightarrow
  \xi_{n+1},
\]
where, conditionally on the deterministic limit,
\begin{equation}\label{eq:two-type-innovation-law}
  \xi_{n+1}\sim
  \mathcal N\left(0,v_{n+1}(1-v_{n+1})\right).
\end{equation}
Moreover, on fixed time intervals, the term
\[
  \frac{\alpha}{\sqrt M}(Z_n^M)^2
\]
vanishes in probability whenever $Z_n^M$ is tight. Thus the limiting
fluctuation recursion is
\begin{equation}\label{eq:two-type-CLT-recursion}
  Z_{n+1}=p'(v_n)Z_n+\xi_{n+1},
\end{equation}
where the Gaussian innovations are independent over time and independent of the
initial limit $Z_0$.

Consequently, if
\[
  Z_0^M=\sqrt M(x_0^M-v_0)\Rightarrow Z_0,
\]
then, for every fixed $T$,
\begin{equation}\label{eq:two-type-CLT}
  (Z_0^M,Z_1^M,\ldots,Z_T^M)
  \Rightarrow
  (Z_0,Z_1,\ldots,Z_T),
\end{equation}
where $(Z_n)$ is defined by \eqref{eq:two-type-CLT-recursion}.  If $Z_0$ has
finite second moment and
\[
  \gamma_n:=\operatorname{Var}(Z_n),
\]
then the covariance recursion is
\begin{equation}\label{eq:two-type-variance-recursion}
  \gamma_{n+1}
  =p'(v_n)^2\gamma_n+v_{n+1}(1-v_{n+1}).
\end{equation}
In particular, for deterministic initial condition $Z_0=0$,
\begin{equation}\label{eq:two-type-explicit-variance}
  \gamma_n
  =
  \sum_{r=0}^{n-1}
  \left(
  \prod_{s=r+1}^{n-1}p'(v_s)^2
  \right)
  v_{r+1}(1-v_{r+1}),
\end{equation}
with the convention that an empty product equals one.

\subsubsection{Stationary Gaussian approximation near a stable fixed point}

Assume that
\[
  p(x)\in(0,1)
  \qquad\text{for every }x\in[0,1],
\]
as is the case under \eqref{eq:two-type-strict-positive}.  Then the finite
chain is irreducible and aperiodic, and we denote its unique invariant law by
$\pi_M$.  Let $r\in(0,1)$ be a fixed point and assume that it is uniformly
globally attracting: for every $\varepsilon>0$ there is
$T_\varepsilon\geq1$ such that
\begin{equation}\label{eq:two-type-uniform-global-attraction}
  \sup_{x\in[0,1]}|p^n(x)-r|\leq\varepsilon,
  \qquad n\geq T_\varepsilon.
\end{equation}
Assume in addition that
\[
  |\lambda|<1,
  \qquad
  \lambda:=p'(r).
\]
A simple sufficient condition for both
\eqref{eq:two-type-uniform-global-attraction} and $|\lambda|<1$ is $L<1$, with
$L$ as in \eqref{eq:two-type-Lipschitz}: in that case the contraction mapping
theorem gives a unique fixed point $r$ and
\[
  |p^n(x)-r|\leq L^n|x-r|\leq L^n
  \qquad (x\in[0,1]).
\]

Under the preceding assumptions, the one-dimensional specialization of
Theorem~\ref{thm:stationary-clt} applies.  Since $p(r)=r$, the limiting
stationary autoregression is
\begin{equation}\label{eq:two-type-stationary-AR}
  Z_{n+1}=\lambda Z_n+\xi_{n+1},
  \qquad
  \xi_{n+1}\sim\mathcal N(0,r(1-r)).
\end{equation}
The stationary variance $\gamma$ solves the one-dimensional Lyapunov equation
\begin{equation}\label{eq:two-type-Lyapunov}
  \gamma=\lambda^2\gamma+r(1-r).
\end{equation}
Because $|\lambda|<1$, this equation has the unique solution
\begin{equation}\label{eq:two-type-stationary-variance}
  \gamma
  =\frac{r(1-r)}{1-\lambda^2}.
\end{equation}
Therefore the stationary Gaussian approximation is
\begin{equation}\label{eq:two-type-stationary-CLT}
  \sqrt M\left(\frac{I^M}{M}-r\right)
  \Rightarrow
  \mathcal N\left(0,\frac{r(1-r)}{1-p'(r)^2}\right),
\end{equation}
where $I^M$ is distributed according to $\pi_M$. Equivalently,
\[
  \frac{I^M}{M}
  \approx
  \mathcal N\left(
  r,
  \frac{1}{M}\frac{r(1-r)}{1-p'(r)^2}
  \right),
\]
subject to the natural truncation to the interval $[0,1]$.
At the level of the integer-valued population count,
\[
  I^M
  \approx
  \mathcal N\left(
  Mr,
  M\frac{r(1-r)}{1-p'(r)^2}
  \right).
\]
Thus the usual binomial variance $r(1-r)/M$ is multiplied by the dynamical
factor $(1-p'(r)^2)^{-1}$. When $|p'(r)|$ is close to one, stationary
fluctuations are amplified; when $p'(r)=0$, the approximation reduces to the
binomial variance scale.

\section{Conclusion}

We have constructed a finite-population stochastic companion for quadratic
stochastic operators.  In this companion model the deterministic QSO gives the
conditional mean of the next-generation composition, while multinomial sampling
adds the finite-population variability responsible for drift, type loss,
fixation, and stationary fluctuations.  This provides a direct bridge between
the deterministic QSO literature and classical finite-population questions in
mathematical biology.

A central point is that the heredity tensor controls more than the deterministic
drift.  Its zero pattern determines the support graph, and the support graph
gives the exact communication-class decomposition of the finite Markov chain.
Thus one can read from the tensor which biological types can be produced from a
given collection of present types, which faces are evolutionarily closed, which
monomorphic populations are absorbing, and when finite sampling can permanently
remove diversity.  This structural information is especially important for
models without mutation, for Volterra heredity, and for boundary-dominated
population dynamics.

On fixed time horizons, the empirical chain follows the deterministic QSO orbit
with high probability, and its fluctuations are governed by the linearization of
$V$ together with the universal multinomial covariance. In the stationary regime, under the stated strict-positivity,
uniform-attraction, and linear-stability assumptions, the invariant empirical
laws concentrate at the attracting deterministic equilibrium and the stationary
cloud is asymptotically Gaussian with covariance determined by a discrete
Lyapunov equation.

The framework is intentionally minimal: population size is fixed, generations
are non-overlapping, pairs are sampled randomly, and offspring are conditionally
independent given the current empirical composition.  These assumptions isolate
the finite-population consequences of the QSO tensor.  Natural biological
extensions include pair-dependent fertility, mutation-selection weighting,
sex-structured or age-structured sampling, density-dependent population size,
and long-time rare transitions between multiple attracting faces or equilibria.
The support-graph and fluctuation methods developed here provide a basis for
studying these extensions.

\section*{Statements and Declarations}

\subsection*{Funding.}
The authors received no specific funding for this work.

\subsection*{Data availability.}
No datasets were generated or analyzed during the current theoretical study.

\subsection*{Competing interests.}
The authors declare that they have no competing interests.



\end{document}